\documentclass[11pt,a4paper]{article}

\usepackage[margin=1in]{geometry}
\usepackage{amsmath}
\usepackage{amssymb}
\usepackage{graphicx}
\usepackage{subcaption}
\usepackage{xcolor}
\usepackage{tikz}
\usepackage[numbers,sort&compress]{natbib}
\usepackage[hidelinks]{hyperref}

\newcommand{\bv}[1]{\mathbf{#1}}
\newcommand{\dd}{\mathrm{d}}
\newcommand{\x}{\bv{x}}

\newcommand{\rc}{\bv{r}}
\newcommand{\surf}{\bv{S}}
\newcommand{\no}{\bv{n}_f}

\newcommand{\tanhat}{\hat{\bv{t}}}
\newcommand{\norhat}{\hat{\bv{n}}}
\newcommand{\binorhat}{\hat{\bv{b}}}
\newcommand{\erho}{\hat{\bv{e}}_{\rho}}
\newcommand{\curvature}{\kappa}
\newcommand{\torsion}{\tau}
\newcommand{\thetators}{\theta_i}
\newcommand{\thetamode}{\theta_m(s,\theta)}
\newcommand{\crossradius}{\rho}
\newcommand{\maxcrossradius}{r_f}
\newcommand{\epsslend}{\epsilon}
\newcommand{\ddrhods}{\crossradius^\prime(s)}

\newcommand{\sdum}{\tilde{s}}
\newcommand{\thetadum}{\tilde{\theta}}
\newcommand{\dthetaprime}{\theta_m(\sdum,\thetadum)}
\newcommand{\ddrhodsprime}{\crossradius^\prime(\sdum)}
\newcommand{\bvR}{\bv{R}}
\newcommand{\bvRo}{\bv{R}_0}
\newcommand{\Deltaerhorho}
{\boldsymbol{\mathcal{D}}^{(s,\theta)}_{(\sdum,\thetadum)}}

\newcommand{\activity}{\mathcal{A}}
\newcommand{\modactiv}{\hat{\mathcal{A}}}
\newcommand{\Damkohler}{\mathrm{Da}}

\newcommand{\kerone}{K_1}
\newcommand{\kertwo}{K_2}
\newcommand{\sign}[1]{\operatorname{sign}\left(#1\right)}

\newcommand{\zerothorder}[1]{{#1}^{(0)}}
\newcommand{\firstorder}[1]{{#1}^{(1)}}
\newcommand{\outerexp}[1]{{#1}^{(o)}}
\newcommand{\innerexp}[1]{{#1}^{(i)}}
\newcommand{\expouterkernelininner}[1]{{#1}^{(o)\in(i)}}

\newcommand{\curlyE}{\mathcal{E}}

\newcommand{\curlyH}{\mathcal{H}}
\newcommand{\curlyI}{\mathcal{I}}
\newcommand{\curlyK}{\mathcal{K}}

\newcommand{\curlyO}{\mathcal{O}}

\newcommand{\curlyW}{\mathcal{W}}

\title{
Slender Diffusion Theory for Reactive Fibres I:
Generalisation to Complex Reaction Kinetics
\thanks{PK and CM acknowledge funding from the Research and Innovation
Foundation of the Republic of Cyprus under Contract No.
EXCELLENCE/0524/0363 for the Excellence Hub project
``MICROFIBRES'', awarded to PK.}
}

\author{
Christos Marangos\textsuperscript{1},
Lyndon Koens\textsuperscript{2},
Thomas Montenegro-Johnson\textsuperscript{3},
Panayiota Katsamba\textsuperscript{4}
\\[1em]
\small \textsuperscript{1}Computation-based Science and Technology Research Center,\\
\small The Cyprus Institute, Aglantzia 2121, Nicosia, Cyprus.
\\[0.5em]
\small \textsuperscript{2}School of Mathematical Sciences,\\
\small Adelaide University, Adelaide 5005, Australia.
\\[0.5em]
\small \textsuperscript{3}Mathematics Institute, University of Warwick,\\
\small Coventry CV4 7EZ, United Kingdom.
\\[0.5em]
\small \textsuperscript{4}Department of Chemical Engineering,\\
\small Cyprus University of Technology, PO Box 50329,\\
\small 3603 Limassol, Cyprus.\\
\small \texttt{panayiota.katsamba@cut.ac.cy}
}
\date{}

\begin{document}
\maketitle

\begin{abstract}
Slender fibres are ubiquitous sites of diffusion-controlled transport, from catalysis and biological uptake to electrochemical devices, dissolving materials and environmental release. Their surface chemistry is rarely a prescribed source: the local flux may depend on the concentration it generates and vary along and around a curved fibre. Models of these systems require solving an exterior Laplace problem with Robin boundary conditions
around the slender filament. The feedback couples the local surface chemistry to the non-local three-dimensional concentration field, making direct calculations costly for geometrically complex and chemically heterogeneous filaments. Here we generalise the slender asymptotic framework for chemically active filaments developed in Katsamba \textit{et al.} 2020 to include surface flux laws that depend on the unknown local concentration and may vary arbitrarily around the fibre circumference. A matched-asymptotic expansion of the boundary-integral formulation is used to determine the leading and first algebraic order behaviour in slenderness. 
We recover the prescribed surface activity model of Katsamba \textit{et al.} 2020 in the appropriate limit and specialise the framework to linear reaction kinetics, in which the concentration-dependent contribution to the surface flux is proportional to the local concentration. At finite Damk\"ohler number, the leading and first-order mean angular modes satisfy two implicit one-dimensional linear integral equations, solved iteratively, while the remaining angular modes follow algebraic equations. Thus, the theory reduces the three-dimensional exterior reaction-diffusion problem to two regularised centreline integrals and an algebraic Fourier-mode reconstruction. 
Comparisons with prolate-spheroidal series and boundary-element solutions demonstrate close agreement. Examples further show how bending, helical winding and reaction strength modify surface concentrations. The prescribed activity is recovered continuously as the concentration-dependent reaction contribution vanishes.
\end{abstract}



\section{Introduction}\label{introduction}

Diffusive transport is among the most pervasive mechanisms in nature and technology. It governs the redistribution of chemical species, heat and charge in natural and engineered systems. Applications include heterogeneous catalysis, biological uptake, environmental release, electrochemical devices and porous materials \cite{crank1975mathematics,bird2007transport,newman2004electrochemical}. When diffusion relaxes rapidly relative to changes in geometry or surface chemistry, the surrounding scalar field is quasi-steady. Assuming a constant diffusivity, negligible advection and no bulk sources or reactions in the bulk, the field is harmonic, satisfying Laplace's equation with interfacial boundary conditions that describe production, absorption, or surface reactions. This common structure also underlies electrostatics, steady heat conduction, potential flow and other problems in which geometry controls the long-ranged interactions.

A particularly important class of such problems concerns the diffusion around slender filaments, fibres and rods, whose lengths greatly exceed their cross-sectional radii. Their surface chemistry may prescribe a concentration, flux, impose a mixed Robin condition, or couple the local flux non-linearly to the unknown concentration. Catalytic autophoretic filaments are one example with these coupling boundary conditions \cite{golestanian07,michelin14,montenegrojohnson18}. Others include ionic transport around nanowires and microelectrodes \cite{cui2001nanowire,lieber1998one},  nutrient uptake or secretion by filamentous microorganisms \cite{boswell2007fungal,koch1995bacterial}, and the diffusion-limited dissolution, degradation and additive leaching from microplastic and textile fibres \cite{assuncao23,andrady2011microplastics,chamas20}. In each case, the slender geometry and surface kinetics interact through a nonlocal diffusive field. 
While regularised boundary-integral methods provide numerical approaches for the field around general geometries, \cite{montenegrojohnson15a} the separation of length scales in filaments makes fully resolved three-dimensional calculations costly. This motivates the production of reduced descriptions that can capture the interplay between geometry and surface kinetics.

Slender-body theory and matched asymptotic analysis are central to these reduced descriptions. Slender-body theory has been  developed for viscous flow, in \cite{cox70,johnson80}, and  connected to boundary-integral formulations, in \cite{koens18}.
In phoretic settings, slender-body approximations for electrophoresis and electro-rotation of polarizable particles were derived by \cite{yariv08}. An asymptotic theory for self-diffusiophoretic slender particles with prescribed activity was developed by \cite{schnitzer15}, while boundary-integral and singularity-based formulations have clarified the numerical treatment of phoretic transport \cite{montenegrojohnson15a}. The importance of end shape and cross-sectional profile for the propulsion of catalytic rods was demonstrated in \cite{ibrahim18}, and Damk\"ohler-dependent reaction kinetics were subsequently considered for straight bodies by \cite{yariv20}. 
Moving beyond straight bodies, \cite{katsamba20} developed slender
phoretic theory for chemically active filaments with arbitrary,
generally curved three-dimensional centrelines and prescribed chemical
patterning. 
This framework was subsequently used to derive analytical solutions for canonical shapes \cite{katsamba22}, and was extended to looped and knotted filaments \cite{katsamba24a,katsamba24b}. It recently supported multiphysics extensions, including the coupling of phoretic transport to filament mechanics \cite{makanga2026,Butler2026}.

Despite these advances, existing slender phoretic and diffusion theories remain centred mainly on prescribed activity, or on special kinetic laws for straight particles. A general reduced theory for curved, chemically active filaments with concentration-dependent surface kinetics is still lacking. Moreover, filament tips, curvature, close approach of distant portions of the centreline and heterogeneous surface chemistry can all render leading-order approximations in the slenderness parameter insufficient. These considerations motivate a theory that resolves the first correction in slenderness while retaining the interaction between geometry, surface chemistry and the nonlocal concentration field.

The present work makes two connected advances beyond this prescribed-activity setting. First, we replace a prescribed Neumann condition by a general local flux law $\modactiv(c,s,\theta)$ that may depend on the unknown surface concentration. Physically, this moves the theory from a fixed source distribution to finite interfacial kinetics. For example,  the local flux may be enhanced or inhibited by the concentration produced by the filament as a whole. Linear reaction kinetics provide the simplest example, but the formulation also supplies the asymptotic structure needed for nonlinear kinetic laws and, after a choice of signs and constants, mixed Robin-type conditions. This distinction is essential for reactive fibres, catalytic surfaces, uptake problems and dissolution or leaching processes, because the reactions and diffusion feed back on one another, rather than acting  sequentially. 

Secondly, we retain an arbitrary azimuthal dependence through determining the first algebraic correction in slenderness. Real fibres are rarely axisymmetric: chemical functionalisation, catalytic coatings, damage and biofilms may vary around the circumference as well as along the centreline. This angular structure is needed whenever surface concentration gradients drive subsequent phoretic slip or interfacial transport. At first order, curvature couples neighbouring Fourier modes, so that surface heterogeneity and filament geometry cannot in general be treated independently. The resulting formulation retains the geometric information required to describe general surface chemistry while coupling the local flux to concentration.

There is also a more fundamental mathematical motivation. Slender-body reductions represent harmonic fields through singularity distributions supported along centrelines, with curvature modifying their nonlocal interactions. For prescribed pointwise flux, the exterior Laplace problem to a filament  defines a Neumann-to-Dirichlet map \cite{ohm2025} from surface flux to surface concentration; its inverse, the Dirichlet-to-Neumann map, is closely related to Steklov problems. A theory that retains the angular boundary response of a curved slender filament can therefore provide a concrete asymptotic setting in which to examine these operators. 
We muse further on this viewpoint in the discussion of our findings. 

In this work, we extend beyond prescribed activity to a fully general local flux law  $\modactiv(c,s,\theta)$ with concentration-dependence, longitudinal and angular variations, 
and develop a generalised slender diffusion theory (SDT) for chemically active filaments, retaining the leading and first algebraic orders in slenderness. 
The theory extends the boundary-integral and matched-asymptotic framework of \cite{katsamba20}, retaining the leading and first algebraic orders in slenderness. We thus retain the principal geometric expansions and matching steps to provide readers with a self-contained derivation and to identify precisely the changes introduced by concentration-dependent activity and angular dependence  with first order accuracy in the slenderness. 
The leading-order prescribed-activity relations are recovered. 
Fourier decomposition then reduces the three-dimensional exterior problem to regularised centreline integral operators and an algebraic reconstruction of the angular modes.
We test the equations on fibres with prescribed surface activity (PSA) and linear reaction kinetics (LRK) with an order-one Damk\"ohler number. For LRK, the zeroth Fourier modes satisfy linear implicit integral equations, solved by fixed-point iteration initialised from PSA. Validation against prolate-spheroidal series and boundary-element solutions precedes examples examining curvature, helical winding and reaction strength, including recovery of PSA as the concentration-dependent reaction contribution vanishes.  

The present paper establishes the general asymptotic framework, linear reaction kinetics for a finite Damk\"ohler number, reduction for linear reaction kinetics, and its validation for representative filament geometries. The companion paper, \emph{Slender Diffusion Theory for Reactive Fibres II: Kinetic Regimes and Analytical Reductions}, uses this framework to examine distinguished kinetic scalings, nonlinear reaction laws and analytical reductions.

Section~\ref{problem_description} formulates the problem, and Section~\ref{general_asymptotic_solution} develops the general asymptotic reduction and its Fourier representation. Sections~\ref{PSA} and \ref{LRK}  specialise the theory to prescribed surface activity and linear reaction kinetics, respectively.  Section~\ref{validation_results} presents validation against prolate-spheroidal and boundary-element solutions, followed by representative results for curved and helical filaments.  Appendices~\ref{appendix_fourier_modes}-\ref{appendix_LRK_algorithm} provide the Fourier derivation, convergence and numerical validation of the integral operators, and the numerical algorithm for linear reaction kinetics.

\section{Problem description}\label{problem_description}
The geometric parametrisation of the filament and boundary-integral representation follow the slender phoretic framework developed in \cite{katsamba20}. We restate the required elements here to keep the present treatment self-contained and to establish the notation used throughout. The essential extension enters in the asymptotic reduction below: the surface flux $\modactiv (c,s,\theta)$ depends on the unknown local concentration and must therefore be expanded and matched consistently with the concentration field. This coupling modifies the modal equations and requires additional  analysis for general azimuthal dependence at leading and first algebraic orders.

\subsection{Filament geometry}\label{filament_geometry}
\begin{figure}[htbp]
\centering
\includegraphics[width=0.8\linewidth]{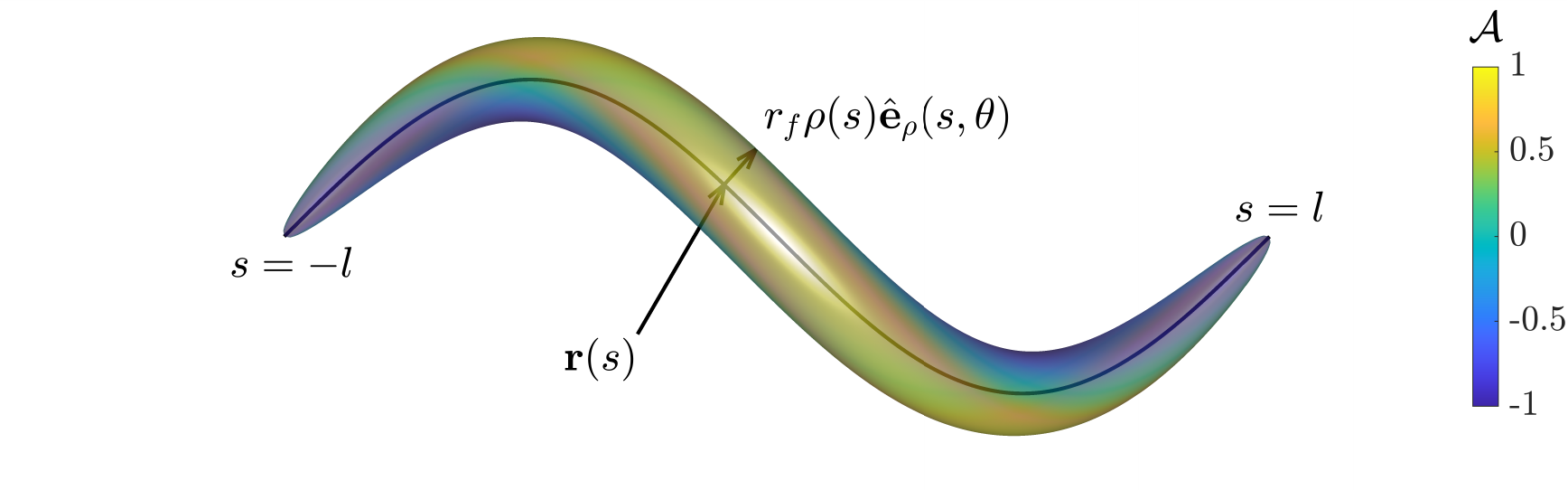}
\caption{Geometry of a chemically active slender filament. The surface is parametrised by the centreline arclength $-l\le s\le l$ and the azimuthal angle $-\pi<\theta\le\pi$. Here, $\rc(s)$ is the centreline, $\maxcrossradius$ is the maximal cross-sectional radius, $\crossradius(s)$ is the radius profile, and $\erho(s,\theta)$ is the local radial unit vector. The surface flux $\activity$ may depend on both position and the local concentration. The slenderness parameter is $\epsslend=\maxcrossradius/l\ll1$.}
\label{geom_fig}
\end{figure}

We consider a chemically active slender filament immersed in an unbounded fluid domain, as illustrated in Fig.~\ref{geom_fig}. The filament occupies a bounded region $V_f$ with boundary $S_f=\partial V_f$, and the surrounding fluid occupies $\Omega=\mathbb{R}^3\setminus V_f$. The unit normal $\no$ on $S_f$ points out of the filament and into the fluid.

The centreline $\rc(s)$ is parametrised by arclength, with $-l\le s\le l$, where $l$ is the filament half-length. We denote its orthonormal tangent, normal and binormal frame by $\{\tanhat(s),\norhat(s),\binorhat(s)\}$. These vectors satisfy the Serret-Frenet relations
\begin{gather}
\frac{\dd\rc}{\dd s} =\tanhat,\quad \frac{\dd\tanhat}{\dd s}=\curvature\norhat, \quad \frac{\dd\norhat}{\dd s}=-\curvature\tanhat+\torsion\binorhat, \quad \frac{\dd\binorhat}{\dd s}=-\torsion\norhat,
\label{serret_frenet_eqns}
\end{gather}
where $\curvature(s)$ and $\torsion(s)$ are the centreline curvature and torsion, respectively. For a straight filament, the normal and binormal may be chosen as fixed orthogonal vectors perpendicular to the tangent, with $\curvature=\torsion=0$.

At each centreline position, the filament has a circular cross-section of radius $\maxcrossradius\crossradius(s)$, where $\maxcrossradius$ is the maximal cross-sectional radius and $0\le\crossradius(s)\le1$ is the dimensionless radius profile. The surface is parametrised by
\begin{gather}
\surf(s,\theta)=\rc(s)+\maxcrossradius\crossradius(s)\erho(s,\theta), \quad -\pi<\theta\le\pi, \nonumber \\
\erho(s,\theta)=\cos\thetamode\,\norhat(s)+\sin\thetamode\,\binorhat(s), \quad \thetamode=\theta-\thetators(s), \quad \thetators'(s)=\torsion(s).
\label{surface_parametrisation}
\end{gather}
The angle $\thetators(s)$ accounts for rotation of the Serret--Frenet frame, so that differentiation at fixed $\theta$ gives
\begin{gather}
\frac{\partial\erho}{\partial s}=-\curvature(s)\cos\thetamode\,\tanhat(s).
\label{erho_arclength_derivative}
\end{gather}
The filament is slender when $\epsslend=\maxcrossradius/l\ll1$. We assume a smooth, non-self-intersecting centreline and a surface that does not intersect itself. Away from the filament tips, the geometry varies on the centreline length scale, with the local cross-sectional radius small compared with the radius of curvature. Distinct portions of the centreline are assumed not to approach within a distance comparable to the filament thickness. The behaviour near the tips depends on the prescribed radius profile and is considered separately when assessing the validity of the slender approximation.

\subsection{Diffusion problem and nondimensionalisation}\label{model}
Transport of solute in the surrounding fluid is assumed to be dominated by molecular diffusion. For a characteristic fluid velocity $U$ and solute diffusivity $D$, the radius-based P\'eclet number is
\begin{gather}
\mathrm{Pe}=\frac{U\maxcrossradius}{D}.
\label{peclet_defn}
\end{gather}
 We  consider the concentration behaviour in the limit $\mathrm{Pe} \ll 1$ allowing us to neglect the advective transport and consider a steady diffusion problem. The same formulation applies instantaneously in a quasi-steady setting, provided that diffusion equilibrates sufficiently rapidly compared with changes in the filament geometry or surface chemistry. The concentration field therefore satisfies
\begin{gather}
\nabla^2 c=0 \quad \text{in }\Omega,
\label{laplace_eq}
\end{gather}
together with the far-field condition
\begin{gather}
c(\x)\to0 \quad \text{as }|\x|\to\infty.
\label{farfield}
\end{gather}
If the ambient concentration is nonzero, $c$ denotes the disturbance relative to that background, and the surface reaction law below is understood to incorporate the corresponding concentration shift.

Solute is released or absorbed at the filament surface according to the general interfacial flux condition
\begin{gather}
-D\,\no\cdot\nabla c=\modactiv(c,\x), \quad \x\in S_f.
\label{flux_bc}
\end{gather}
Here, $\modactiv$ is the local surface flux, with positive and negative values corresponding to release and absorption, respectively. On the parametrised surface, we write this dependence as $\modactiv(c,s,\theta)$, where the concentration argument is the local surface value $c(s,\theta)$.

The formulation permits variations in the surface chemistry with both centreline arclength and azimuthal angle. Prescribed activity corresponds to $\modactiv(c,s,\theta)=\activity(s,\theta)$, whereas concentration-dependent kinetics couple the surface flux to the unknown concentration. For the asymptotic expansion developed below, we assume that the reaction law is sufficiently differentiable with respect to $c$ over the concentration range considered. Spatial dependence may be piecewise smooth, with activity interfaces treated separately from smooth portions of the surface.

We nondimensionalise lengths by $l$, the surface flux by a prescribed positive scale $[\modactiv]$, and the concentration by $[c]=\maxcrossradius[\modactiv]/D$
following the concentration scaling used in \cite{katsamba20}. All variables henceforth are dimensionless unless stated otherwise, and the same symbols are retained. In particular, $s\in[-1,1]$, curvature and torsion are scaled by $l^{-1}$, and the surface becomes
\begin{gather}
\surf(s,\theta)=\rc(s)+\epsslend\crossradius(s)\erho(s,\theta).
\label{surface_parametrisation_dimensionless}
\end{gather}
The dimensionless boundary-value problem is
\begin{gather}
\nabla^2 c=0 \quad \text{in }\Omega, \quad c(\x)\to0 \quad \text{as }|\x|\to\infty, \nonumber \\
-\epsslend\,\no\cdot\nabla c=\modactiv(c,s,\theta) \quad \text{on }S_f.
\label{dimensionless_diffusion_problem}
\end{gather}
The factor $\epsslend$ in the surface condition follows from using $l$ as the length scale and $\maxcrossradius[\modactiv]/D$ as the concentration scale.

\subsection{Boundary-integral formulation}\label{BI_description}
Following \cite{katsamba20}, we express the exterior diffusion problem as a boundary integral using the free-space Green's function for Laplace's equation. With the nondimensionalisation introduced above, the surface concentration satisfies
\begin{gather}
2\pi c(s,\theta)=\int_{-1}^{1}\int_{-\pi}^{\pi}\left[\frac{\modactiv(c,\sdum,\thetadum)}{\epsslend|\bvR|}\left|\frac{\partial\surf}{\partial\sdum}\times\frac{\partial\surf}{\partial\thetadum}\right|\right. \left.-\frac{c(\sdum,\thetadum)\bvR}{|\bvR|^3}\cdot\left(\frac{\partial\surf}{\partial\sdum}\times\frac{\partial\surf}{\partial\thetadum}\right)\right]\dd\thetadum\,\dd\sdum,
\label{diffusion_BI_dimensionless}
\end{gather}
where $\modactiv(c,\sdum,\thetadum)$ is evaluated at the local source concentration $c(\sdum,\thetadum)$. The first and second terms are the single-layer and double-layer contributions, respectively. The minus sign in the second term accounts for the inward orientation of $\partial_{\sdum}\surf\times\partial_{\thetadum}\surf$. Unlike the prescribed activity in \cite{katsamba20}, the surface flux here may depend explicitly on the unknown concentration.

The surface separation vector is
\begin{gather}
\bvR(s,\theta,\sdum,\thetadum)=\surf(s,\theta)-\surf(\sdum,\thetadum)=\bvRo(s,\sdum)+\epsslend\Deltaerhorho, \nonumber \\
\bvRo(s,\sdum)=\rc(s)-\rc(\sdum), \quad \Deltaerhorho=\crossradius(s)\erho(s,\theta)-\crossradius(\sdum)\erho(\sdum,\thetadum).
\label{R_R0_radial_difference}
\end{gather}

Evaluating the surface derivatives in Eq.~\eqref{diffusion_BI_dimensionless}, we write
\begin{gather}
2\pi c(s,\theta)=\int_{-1}^{1}\int_{-\pi}^{\pi}\left[\kerone(s,\theta,\sdum,\thetadum)+\kertwo(s,\theta,\sdum,\thetadum)\right]\dd\thetadum\,\dd\sdum,
\label{asymptotic_BI_kernels}
\end{gather}
where, following the geometric expansion in \cite{katsamba20}, the single-layer and double-layer kernels take the forms
\begin{gather}
\kerone=\frac{\crossradius(\sdum)\modactiv(c,\sdum,\thetadum)}{|\bvR|}\left[1-\epsslend\crossradius(\sdum)\curvature(\sdum)\cos\dthetaprime+\curlyO(\epsslend^2)\right], \nonumber \\
\kertwo=\epsslend\frac{\crossradius(\sdum)c(\sdum,\thetadum)}{|\bvR|^3}\bvR\cdot\left\{\erho(\sdum,\thetadum)-\epsslend\left[\ddrhodsprime\tanhat(\sdum)+\crossradius(\sdum)\curvature(\sdum)\cos\dthetaprime\,\erho(\sdum,\thetadum)\right]\right\}.
\label{kernels}
\end{gather}
Direct numerical solution using a boundary-element method requires careful quadrature of the surface integrals to maintain accuracy \citep{montenegrojohnson15a}. Alternatively, exploiting $\epsslend\ll1$ reduces these integrals to one-dimensional relations along the centreline \citep{katsamba20}. We develop this asymptotic reduction below, retaining concentration-dependent activity and contributions through $\curlyO(\epsslend)$.

\section{General asymptotic solution}\label{general_asymptotic_solution}
\subsection{Outer and inner kernel expansions}\label{outer_inner_kernel_expansions}
The kernels in Eq.~\eqref{kernels} are expanded in an outer region, where $|\sdum-s|=\curlyO(1)$, and an inner region, where $|\sdum-s|=\curlyO(\epsslend)$. We use the geometric expansions derived in Appendix~A of \cite{katsamba20}, replacing the prescribed activity by the concentration-dependent flux $\modactiv(c,s,\theta)$. Both $c$ and $\modactiv$ remain unexpanded at this stage. Orders refer to algebraic powers of $\epsslend$, with possible logarithmic dependence left implicit.

In the outer region, Eqs.~(A2)--(A3) of \cite{katsamba20} give
\begin{gather}
\outerexp{\kerone}=\frac{\crossradius(\sdum)\modactiv(c,\sdum,\thetadum)}{|\bvRo|}\left\{1-\epsslend\left[\crossradius(\sdum)\curvature(\sdum)\cos\dthetaprime+\frac{\bvRo\cdot\Deltaerhorho}{|\bvRo|^2}\right]+\curlyO(\epsslend^2)\right\}, \nonumber \\
\outerexp{\kertwo}=\epsslend\frac{\crossradius(\sdum)c(\sdum,\thetadum)}{|\bvRo|^3}\Bigg\{\bvRo\cdot\erho(\sdum,\thetadum)+\epsslend\Deltaerhorho\cdot\erho(\sdum,\thetadum) -3\epsslend\frac{\bvRo\cdot\erho(\sdum,\thetadum)}{|\bvRo|^2} \bvRo\cdot\Deltaerhorho \nonumber \\
- \epsslend \bvRo \cdot \left[\ddrhodsprime \tanhat(\sdum)+\crossradius(\sdum) \curvature(\sdum)\cos\dthetaprime\,\erho(\sdum,\thetadum)\right]+\curlyO(\epsslend^2)\Bigg\}.
\label{outer_K1_K2}
\end{gather}

For the inner region, we follow the local Taylor expansions in Appendix~A.2 of \cite{katsamba20} and evaluate the arclength integrals using the identities of \cite{koens18}. The algebra is unchanged, with the prescribed activity replaced by $\modactiv(c,s,\theta)$ and its spatial derivatives including the dependence through $c$. Integrating Eqs.~(A21)--(A22) of \cite{katsamba20} over the azimuthal source coordinate therefore gives
\begin{gather}
\int_{-1}^{1}\int_{-\pi}^{\pi}\innerexp{\kerone}\dd\thetadum\dd\sdum=\crossradius(s)\int_{-\pi}^{\pi}\modactiv(c,s,\thetadum)\left[\ln\left(\frac{2(1-s^2)}{\epsslend^2\crossradius^2(s)}\right)-\ln\left[1-\cos(\theta-\thetadum)\right]\right]\dd\thetadum \nonumber \\
-\epsslend\crossradius^2(s)\curvature(s)\int_{-\pi}^{\pi}\modactiv(c,s,\thetadum)\cos\theta_m(s,\thetadum)\left[\ln\left(\frac{2(1-s^2)}{\epsslend^2\crossradius^2(s)}\right)-\ln\left[1-\cos(\theta-\thetadum)\right]\right]\dd\thetadum \nonumber \\
-2s\int_{-\pi}^{\pi}\frac{\partial}{\partial s}\left[\crossradius(s)\modactiv(c,s,\thetadum)\right]\dd\thetadum +\frac{2s\epsslend^2}{s^2-1}\crossradius^2(s)\ddrhods\int_{-\pi}^{\pi}\modactiv(c,s,\thetadum)\left[\cos(\theta-\thetadum)-1\right]\dd\thetadum \nonumber \\
+\frac{1}{2}\epsslend\crossradius^2(s)\curvature(s)\int_{-\pi}^{\pi}\modactiv(c,s,\thetadum)\left[\cos\theta_m(s,\thetadum)+\cos\thetamode\right] \nonumber \\
\times\left[\ln\left(\frac{2(1-s^2)}{\epsslend^2\crossradius^2(s)}\right)-2-\ln\left[1-\cos(\theta-\thetadum)\right]\right]\dd\thetadum +\curlyO(\epsslend^2),
\label{inner_K1_integrated}
\end{gather}
and
\begin{gather}
\int_{-1}^{1}\int_{-\pi}^{\pi}\innerexp{\kertwo}\dd\thetadum\dd\sdum=-\int_{-\pi}^{\pi}c(s,\thetadum)\dd\thetadum \nonumber \\
+\frac{1}{2}\epsslend\crossradius(s)\curvature(s)\int_{-\pi}^{\pi}c(s,\thetadum)\cos\theta_m(s,\thetadum)\left[\ln\left(\frac{2(1-s^2)}{\epsslend^2\crossradius^2(s)}\right)-\ln\left[1-\cos(\theta-\thetadum)\right]\right]\dd\thetadum \nonumber \\
-\frac{1}{2}\epsslend\crossradius(s)\curvature(s)\int_{-\pi}^{\pi}c(s,\thetadum)\left[\cos\theta_m(s,\thetadum)+\cos\thetamode\right]\dd\thetadum \nonumber \\
+\frac{2s\epsslend^2}{s^2-1}\crossradius(s)\int_{-\pi}^{\pi}\left[\cos(\theta-\thetadum)-1\right]\frac{\partial}{\partial s}\left[\crossradius(s)c(s,\thetadum)\right]\dd\thetadum+\curlyO(\epsslend^2 c).
\label{inner_K2_integrated}
\end{gather}
Following \cite{katsamba20}, the displayed terms proportional to $\epsslend^2/(s^2-1)$ are retained to indicate possible nonuniform behaviour near the filament tips. They do not constitute a complete second-order approximation.

\subsection{Common parts of the kernels}\label{common_parts}
The common parts describe the overlap between the inner and outer expansions and must be subtracted when constructing the composite solution. To keep the matching in the original arclength variables, we obtain them by Taylor expanding the outer kernels as $\sdum\to s$. The comparison is understood in the joint limit $\epsslend\ll|\sdum-s|\ll1$, where both descriptions apply. This implements Van Dyke's matching procedure without introducing a stretched arclength coordinate \citep{dyke75,hinch91}. We retain the common contributions corresponding to outer terms through $\curlyO(\epsslend)$ and inner terms through their first correction.

Setting $q=\sdum-s$ and using the Serret--Frenet relations, the geometric quantities required in Eq.~\eqref{outer_K1_K2} have the local expansions
\begin{gather}
\bvRo(s,\sdum)=- q\tanhat(s) - \frac{1}{2} q^2\curvature(s)\norhat(s)+\curlyO\big(q^3\big), \nonumber \\
\erho(\sdum,\thetadum)=\erho(s,\thetadum)-q\curvature(s)\cos\theta_m(s,\thetadum)\tanhat(s)+\curlyO(q^2), \nonumber \\
\crossradius(\sdum)= \crossradius(s)+ q \ddrhods+\curlyO\big(q^2\big), \quad |\bvRo|=|q| \left[1+\curlyO\big(q^2\big)\right],
\label{matching_local_geometry}
\end{gather}
consistent with Eqs.~(A4c) and (A23) of \cite{katsamba20}. Consequently,
\begin{gather}
\Deltaerhorho=\crossradius(s)\left[\erho(s,\theta)-\erho(s,\thetadum)\right] 
+q \left[\crossradius(s) \curvature(s) \cos\theta_m (s,\thetadum)\tanhat(s)-\ddrhods\erho(s,\thetadum)\right]+\curlyO(q^2),
\label{matching_radial_difference}
\end{gather}
and
\begin{gather}
\frac{\bvRo\cdot\Deltaerhorho}{|\bvRo|^2}=-\frac{1}{2}\crossradius(s)\curvature(s)\left[\cos\thetamode+\cos\theta_m(s,\thetadum)\right]+\curlyO(q).
\label{matching_R0_radial_difference}
\end{gather}
The activity prefactor is expanded consistently as
\begin{gather}
\crossradius(\sdum)\modactiv(c,\sdum,\thetadum)=\crossradius(s)\modactiv(c,s,\thetadum)+q\frac{\partial}{\partial s}\left[\crossradius(s)\modactiv(c,s,\thetadum)\right]+\curlyO\big(q^2\big),
\label{matching_activity_prefactor}
\end{gather}
where the derivative includes the dependence of $\modactiv$ on the concentration.

Substitution into Eq.~\eqref{outer_K1_K2} gives the retained single-layer common part
\begin{gather}
\expouterkernelininner{\kerone}=\frac{\crossradius(s)\modactiv(c,s,\thetadum)}{|\sdum-s|}+\sign{\sdum-s}\frac{\partial}{\partial s}\left[\crossradius(s)\modactiv(c,s,\thetadum)\right] \nonumber \\
-\frac{1}{2}\epsslend\frac{\crossradius^2(s)\curvature(s)\modactiv(c,s,\thetadum)}{|\sdum-s|}\left[\cos\theta_m(s,\thetadum)-\cos\thetamode\right].
\label{common_K1}
\end{gather}
The final term combines the curvature correction to the surface Jacobian with the separation correction in Eq.~\eqref{matching_R0_radial_difference}. Eq.~\eqref{common_K1} agrees with Eq.~(A24) of \cite{katsamba20}, with prescribed activity replaced by concentration-dependent activity.

For the double-layer kernel, the local order of $\bvRo\cdot\erho(\sdum,\thetadum)$ must be determined by evaluating the scalar product before assigning its asymptotic order. The linear contribution vanishes since $\tanhat(s)\cdot\erho(s,\thetadum)=0$. The two quadratic contributions in Eq.~\eqref{matching_local_geometry} give
\begin{gather}
\bvRo\cdot\erho(\sdum,\thetadum)=q^2\curvature(s)\cos\theta_m(s,\thetadum)-\frac{1}{2}q^2\curvature(s)\cos\theta_m(s,\thetadum)+\curlyO(q^3) \nonumber \\
=\frac{1}{2} q^2 \curvature(s) \cos\theta_m(s,\thetadum) +\curlyO(q^3).
\label{matching_double_layer_scalar_product}
\end{gather}
Combining Eq.~\eqref{matching_double_layer_scalar_product} with the local expression for $|\bvRo|$ yields
\begin{gather}
\frac{\bvRo\cdot\erho(\sdum,\thetadum)}{|\bvRo|^3}=\frac{\curvature(s)\cos\theta_m(s,\thetadum)}{2|q|}+\curlyO(1)
\quad \text{as }\sdum\to s.
\label{matching_double_layer_singularity}
\end{gather}
Since $\crossradius(\sdum)c(\sdum,\thetadum)=\crossradius(s)c(s,\thetadum)+\curlyO(q)$, the first outer-order term in Eq.~\eqref{outer_K1_K2} therefore gives the retained common part
\begin{gather}
\expouterkernelininner{\kertwo}=\frac{1}{2}\epsslend\frac{\crossradius(s)\curvature(s)c(s,\thetadum)\cos\theta_m(s,\thetadum)}{|\sdum-s|}.
\label{common_K2}
\end{gather}
The bounded remainder in Eq.~\eqref{matching_double_layer_singularity} remains in the outer contribution. After multiplication by the outer prefactor, it contributes beyond the inner orders retained in the common part.
Eq.~\eqref{common_K2} includes an additional curvature contribution compared with Eq.~(A25) of \cite{katsamba20}. The term reported there is already captured by the inner solution and lies beyond the outer order retained here, so it is excluded from the present overlap subtraction.

The additional contribution vanishes after angular integration for an azimuthally uniform concentration, but must be retained for general angular dependence. The common parts are subtracted from the retained outer kernels before integration, and the integrated inner contributions are then added to construct the composite solution below.

\subsection{Composite solution}\label{composite_solution}
The composite approximation of Eq.~\eqref{asymptotic_BI_kernels} is obtained by adding the inner and outer contributions and subtracting their common parts. To the retained asymptotic order, this gives
\begin{gather}
2\pi c(s,\theta) = \int_{-1}^{1}\int_{-\pi}^{\pi}\left(\outerexp{\kerone}+\outerexp{\kertwo}+\innerexp{\kerone}+\innerexp{\kertwo}-\expouterkernelininner{\kerone}-\expouterkernelininner{\kertwo}\right)\dd\thetadum\dd\sdum.
\label{composite_solution_kernels}
\end{gather}
The arclength integral over the sign function simplifies to
\begin{gather}
\int_{-1}^{1}\sign{\sdum-s}\dd\sdum=-2s.
\label{sign_integral}
\end{gather}
After integration along the centreline, the common part $\expouterkernelininner{\kerone}$ in Eq.~\eqref{common_K1} contains the same arclength derivative term as the integrated inner kernel $\innerexp{\kerone}$ in Eq.~\eqref{inner_K1_integrated}. These terms cancel when the common part is subtracted from the sum of the inner and outer contributions. Retaining contributions through $\curlyO(\epsslend)$, we discard the second-order terms in the outer kernel $\outerexp{\kertwo}$ in Eq.~\eqref{outer_K1_K2} and the second-order endpoint terms in the integrated inner kernels $\innerexp{\kerone}$ and $\innerexp{\kertwo}$ in Eqs.~\eqref{inner_K1_integrated} and \eqref{inner_K2_integrated}, respectively. This yields the following expression, where the outer and common contributions are displayed separately but are understood to be combined before integration along the centreline.
\begin{gather}
2\pi c(s,\theta) = \crossradius(s)\int_{-\pi}^{\pi}\modactiv(c,s,\thetadum)\left[\ln\left(\frac{2(1-s^2)}{\epsslend^2\crossradius^2(s)}\right)-\ln\left(1-\cos(\theta-\thetadum)\right)\right]\dd\thetadum \nonumber \\
-\epsslend\crossradius^2(s)\curvature(s)\int_{-\pi}^{\pi}\modactiv(c,s,\thetadum)\cos\theta_m(s,\thetadum)\left[\ln\left(\frac{2(1-s^2)}{\epsslend^2\crossradius^2(s)}\right)-\ln\left(1-\cos(\theta-\thetadum)\right)\right]\dd\thetadum \nonumber \\
+\frac{1}{2}\epsslend\crossradius^2(s)\curvature(s)\int_{-\pi}^{\pi}\modactiv(c,s,\thetadum)\left[\cos\theta_m(s,\thetadum)+\cos\theta_m(s,\theta)\right]\left[\ln\left(\frac{2(1-s^2)}{\epsslend^2\crossradius^2(s)}\right)-2\right]\dd\thetadum \nonumber \\
-\frac{1}{2} \epsslend\crossradius^2(s)\curvature(s)\int_{-\pi}^{\pi}\modactiv(c,s,\thetadum)\left[\cos\theta_m(s,\thetadum)+\cos\theta_m(s,\theta)\right]\ln\left(1-\cos(\theta-\thetadum)\right)\dd\thetadum \nonumber \\
- \int_{-\pi}^{\pi} c(s,\thetadum)\dd\thetadum -\frac{1}{2}\epsslend\crossradius(s)\curvature(s)\int_{-\pi}^{\pi}c(s,\thetadum)\left[\cos\theta_m(s,\thetadum)+\cos\theta_m(s,\theta)\right]\dd\thetadum \nonumber \\
+\frac{1}{2}\epsslend\crossradius(s)\curvature(s)\int_{-\pi}^{\pi}c(s,\thetadum)\left[\ln\left(\frac{2(1-s^2)}{\epsslend^2\crossradius^2(s)}\right)-\ln\left(1-\cos(\theta-\thetadum)\right)\right]\cos\theta_m(s,\thetadum)\dd\thetadum \nonumber \\
+ \int_{-1}^{1} \frac{\crossradius(\sdum)}{|\bvRo|} \int_{-\pi}^{\pi} \modactiv(c,\sdum,\thetadum) \dd\thetadum\dd\sdum -\int_{-1}^{1} \frac{\crossradius(s)}{|\sdum-s|}\int_{-\pi}^{\pi}\modactiv(c,s,\thetadum)\dd\thetadum\dd\sdum \nonumber \\
-\epsslend \int_{-1}^{1} \frac{\crossradius(\sdum)}{|\bvRo|}\int_{-\pi}^{\pi}\modactiv(c,\sdum,\thetadum)\left[\crossradius(\sdum)\curvature(\sdum)\cos\dthetaprime+\frac{\bvRo}{|\bvRo|^2}\cdot\Deltaerhorho\right]\dd\thetadum\dd\sdum \nonumber \\
+\epsslend \int_{-1}^{1} \frac{\crossradius(\sdum)}{|\bvRo|^3}\int_{-\pi}^{\pi} c(\sdum,\thetadum)\bvRo\cdot\erho(\sdum,\thetadum)\dd\thetadum\dd\sdum \nonumber \\
+\frac{1}{2} \epsslend\crossradius^2 (s)\curvature(s)\int_{-1}^{1}\frac{1}{|\sdum-s|} \int_{-\pi}^{\pi}\modactiv(c,s,\thetadum)\left[\cos\theta_m(s,\thetadum)-\cos\theta_m(s,\theta)\right]\dd\thetadum\dd\sdum \nonumber \\
-\frac{1}{2} \epsslend \crossradius(s) \curvature(s)\int_{-1}^{1}\frac{1}{|\sdum-s|}\int_{-\pi}^{\pi}c(s,\thetadum)\cos\theta_m(s,\thetadum)\dd\thetadum\dd\sdum.
\label{composite_solution_generalised}
\end{gather}

\subsection{Solution in Fourier modes}\label{solution_fourier_modes}
Since the surface activity may depend on the unknown concentration, both quantities must be expanded consistently. Extending the prescribed-activity setting of \cite{katsamba20}, we write
\begin{gather}
c=\zerothorder{c}+\epsslend\firstorder{c}+\curlyO(\epsslend^2), \quad \modactiv=\zerothorder{\modactiv}+\epsslend\firstorder{\modactiv}+\curlyO(\epsslend^2).
\label{c_A_eps_expansion}
\end{gather}
The coefficients may retain logarithmic dependence on $\epsslend$, and the expansions are assumed to remain ordered in the regime considered. The activity coefficients follow by substituting the concentration expansion and any assumed scalings of the kinetic parameters into the reaction law. Their argument $c$ denotes any dependence on $\zerothorder{c}$ at leading order and, in general, on both $\zerothorder{c}$ and $\firstorder{c}$ at first order.

At each algebraic order $k=0,1$, we resolve the angular dependence using Fourier modes in the torsion-corrected angle $\thetamode$, as
\begin{gather}
2\pi\crossradius(s)\modactiv^{(k)}(c,s,\theta)=\modactiv^{(k)}_0(c,s) 
+\sum_{n=1}^{\infty}\Big[\modactiv^{(k)}_{c,n}(c,s)\cos\big(n\theta_m(s,\theta)\big)+\modactiv^{(k)}_{s,n}(c,s)\sin\big(n\theta_m(s,\theta)\big)\Big], \nonumber \\
2\pi c^{(k)}(s,\theta)=c^{(k)}_0(s)+\sum_{n=1}^{\infty}\Big[c^{(k)}_{c,n}(s)\cos\big(n\theta_m(s,\theta)\big)+c^{(k)}_{s,n}(s)\sin\big(n\theta_m(s,\theta)\big)\Big].
\label{fourier_decomp_lead_next}
\end{gather}
The subscripts $c,n$ and $s,n$ denote cosine and sine modes, respectively, and the definition of the activity modes includes the factor $\crossradius(s)$. Substituting Eqs.~\eqref{c_A_eps_expansion} and \eqref{fourier_decomp_lead_next} into Eq.~\eqref{composite_solution_generalised} allows the angular integrals to be evaluated analytically. Collecting the corresponding algebraic orders and Fourier modes gives the relations below, with the calculations provided in Appendix~\ref{appendix_fourier_modes}.

At leading order, the modal equations are
\begin{gather}
2\zerothorder{c}_0(s)=\zerothorder{\modactiv}_0(c,s)\ln\left(\frac{4(1-s^2)}{\epsslend^2\crossradius^2(s)}\right)+\curlyI_1\big(\zerothorder{\modactiv}_0,s\big), \nonumber \\
\zerothorder{c}_{c,n}(s)=\frac{1}{n}\zerothorder{\modactiv}_{c,n}(c,s), \quad \zerothorder{c}_{s,n}(s)=\frac{1}{n}\zerothorder{\modactiv}_{s,n}(c,s),
\label{c_lead_fourier_modes}
\end{gather}
while at next order, the modal equations are
\begin{gather}
2\firstorder{c}_0(s)=\firstorder{\modactiv}_0(c,s)\ln\left(\frac{4(1-s^2)}{\epsslend^2\crossradius^2(s)}\right)+\curlyI_1\big(\firstorder{\modactiv}_0,s\big)-\frac{1}{2}\crossradius(s)\curvature(s)\zerothorder{\modactiv}_{c,1}(c,s) \nonumber \\
-\curlyI_2\big(\crossradius\zerothorder{\modactiv}_{c,1},s\big)+\curlyI_3\big(\crossradius\zerothorder{\modactiv}_{s,1},s\big), \nonumber \\
\firstorder{c}_{c,1}(s)=\firstorder{\modactiv}_{c,1}(c,s)+\frac{1}{2}\crossradius(s)\curvature(s)\left(\ln\left[\frac{4(1-s^2)}{\epsslend^2\crossradius^2(s)}\right]-3\right)\zerothorder{\modactiv}_0(c,s)-\crossradius(s)\curlyI_4\big(\zerothorder{\modactiv}_0,s\big), \nonumber \\
\firstorder{c}_{c,n}(s)=\frac{1}{n}\firstorder{\modactiv}_{c,n}(c,s)+\frac{1}{2n(n-1)}\crossradius(s)\curvature(s)\zerothorder{\modactiv}_{c,n-1}(c,s), \quad n\ge2, \nonumber \\
\firstorder{c}_{s,1}(s)=\firstorder{\modactiv}_{s,1}(c,s)-\crossradius(s)\curlyI_5\big(\zerothorder{\modactiv}_0,s\big), \nonumber \\
\firstorder{c}_{s,n}(s)=\frac{1}{n}\firstorder{\modactiv}_{s,n}(c,s)+\frac{1}{2n(n-1)}\crossradius(s)\curvature(s)\zerothorder{\modactiv}_{s,n-1}(c,s), \quad n\ge2.
\label{c_next_fourier_modes}
\end{gather}
where we define the following centreline integral operators acting on a scalar function $f$ of arclength,
\begin{gather}
\curlyI_1(f,s)=\int_{-1}^{1}\left[\frac{f(\sdum)}{|\bvRo(s,\sdum)|}-\frac{f(s)}{|\sdum-s|}\right]\dd\sdum, \nonumber \\
\curlyI_2(f,s)=\int_{-1}^{1}\left[\frac{\curvature(\sdum)}{2|\bvRo(s,\sdum)|}-\frac{\bvRo(s,\sdum)\cdot\norhat(\sdum)}{|\bvRo(s,\sdum)|^3}\right]f(\sdum)\dd\sdum, \quad
\curlyI_3(f,s)=\int_{-1}^{1}\frac{\bvRo(s,\sdum)\cdot\binorhat(\sdum)}{|\bvRo(s,\sdum)|^3}f(\sdum)\dd\sdum, \nonumber \\
\curlyI_4(f,s)=\int_{-1}^{1}\left[\frac{\bvRo(s,\sdum)\cdot\norhat(s)}{|\bvRo(s,\sdum)|^3}f(\sdum)+\frac{\curvature(s)f(s)}{2|\sdum-s|}\right]\dd\sdum, \quad
\curlyI_5(f,s)=\int_{-1}^{1}\frac{\bvRo(s,\sdum)\cdot\binorhat(s)}{|\bvRo(s,\sdum)|^3}f(\sdum)\dd\sdum.
\label{integral_operators}
\end{gather}
The operator $\curlyI_1$ describes nonlocal interactions along the centreline. The curvature operators $\curlyI_2$ and $\curlyI_4$ involve normal projections, while the torsion operators $\curlyI_3$ and $\curlyI_5$ involve binormal projections and vanish for planar centrelines. These projections correspond to the first cosine and sine harmonics, respectively. The opposite signs of the normal terms in $\curlyI_2$ and $\curlyI_4$ reflect the use of the source normal $\norhat(\sdum)$ and observation normal $\norhat(s)$, whose projections onto $\bvRo$ have opposite leading local signs. Regularity and convergence of these integrals are discussed in Appendix~\ref{appendix_convergence_validation_integral_operators}.

\section{Prescribed surface activity}\label{PSA}
We first consider a surface flux prescribed independently of the local solute concentration, as in the prescribed-activity description of \cite{scagliarini20}. We refer to this case as prescribed surface activity (PSA), for which $\modactiv(c,\x)=\activity(\x)$. The prescribed activity may vary with both arclength and azimuthal angle, and is held fixed as $\epsslend\to0$. The resulting diffusion problem is linear, with a specified normal flux at the surface. This case provides an explicit reference solution for examining how filament geometry and spatially heterogeneous activity influence the concentration.

Using the activity modes defined by Eq.~\eqref{fourier_decomp_lead_next} for $k=0$, with $\zerothorder{\modactiv}=\activity$, the leading-order relations in Eq.~\eqref{c_lead_fourier_modes} give, for $n\ge1$,
\begin{gather}
2\zerothorder{c}_0 (s)= \activity_0 (s) \ln\left(\frac{4(1-s^2)}{\epsslend^2\crossradius^2(s)}\right) +\curlyI_1 \big(\activity_0 ,s\big) , \nonumber \\
\zerothorder{c}_{c,n} (s)=\frac{1}{n} \activity_{c,n}(s), \quad \zerothorder{c}_{s,n}(s)=\frac{1}{n} \activity_{s,n}(s).
\label{c_lead_modes_PSA}
\end{gather}

Since the prescribed activity has no correction in $\epsslend$, we have $\firstorder{\modactiv}=0$. The next-order concentration therefore arises entirely from the geometric contributions in Eq.~\eqref{c_next_fourier_modes}. Its zeroth Fourier mode satisfies
\begin{gather}
2\firstorder{c}_0 (s)= -\frac{1}{2} \crossradius(s) \curvature(s) \activity_{c,1} (s) -\curlyI_2 \big( \crossradius\activity_{c,1} ,s\big)+\curlyI_3 \big( \crossradius\activity_{s,1} ,s\big),
\label{c_next_zeroth_PSA}
\end{gather}
while the cosine and sine modes satisfy
\begin{gather}
\firstorder{c}_{c,1} (s)= \frac{1}{2} \crossradius(s) \curvature(s) \left(\ln\left[\frac{4(1-s^2)}{\epsslend^2\crossradius^2(s)}\right]-3\right) \activity_0 (s) -\crossradius(s) \curlyI_4 \big(\activity_0 ,s\big), \nonumber \\
\firstorder{c}_{c,n} (s)= \frac{1}{2n(n-1)} \crossradius(s) \curvature(s) \activity_{c,n-1} (s), \quad n\ge2, \nonumber \\
\firstorder{c}_{s,1} (s)=-\crossradius(s) \curlyI_5 \big(\activity_0 ,s\big), \quad \firstorder{c}_{s,n} (s)= \frac{1}{2n(n-1)} \crossradius(s) \curvature(s) \activity_{s,n-1} (s), \quad n\ge2.
\label{c_next_cos_sin_modes_PSA}
\end{gather}
At leading order, these relations recover the prescribed-activity formulation of \cite{katsamba20} and its Fourier representation in \cite{katsamba22}. The next-order expressions incorporate the common double-layer contribution retained in Section~\ref{common_parts}, which is required for general angular dependence. All concentration modes can be evaluated directly from the prescribed activity using the centreline integral operators, without solving an implicit system. The local curvature terms couple neighbouring angular modes, while the binormal operators account for additional couplings in nonplanar geometries.

\section{Linear reaction kinetics}\label{LRK}
We now consider linear reaction kinetics, abbreviated here as LRK, for which the concentration-dependent contribution to the surface flux is linear in the local solute concentration \cite{henry06}. In dimensional variables, the modified activity is
\begin{gather}
\modactiv(c,\x)=\activity(\x)+\curlyK c(\x),
\label{modactiv_dimensional_LRK}
\end{gather}
where $\activity$ is the prescribed background activity and $\curlyK$ is a spatially uniform interfacial kinetic coefficient. The background activity may vary with both arclength and azimuthal angle. Under the flux convention in Eq.~\eqref{flux_bc}, a positive $\curlyK$ describes a surface flux that increases with the local concentration.

Using the nondimensionalisation introduced in Section~\ref{model}, the reaction law becomes
\begin{gather}
\modactiv(c,s,\theta)=\activity(s,\theta)+\Damkohler\,c(s,\theta), \quad \Damkohler=\frac{\curlyK\maxcrossradius}{D},
\label{modactiv_dimensionless_LRK}
\end{gather}
where the Damköhler number gives the ratio of the characteristic diffusion timescale to the reaction timescale. We assume $\Damkohler=\curlyO(\epsslend^0)$ and hold it fixed in the slenderness expansion, so that the concentration-dependent contribution enters at leading algebraic order. Substituting the concentration expansion in Eq.~\eqref{c_A_eps_expansion} into Eq.~\eqref{modactiv_dimensionless_LRK} gives
\begin{gather}
\zerothorder{\modactiv}(c,s,\theta)=\activity(s,\theta)+\Damkohler\,\zerothorder{c}(s,\theta), \quad \firstorder{\modactiv}(c,s,\theta)=\Damkohler\,\firstorder{c}(s,\theta),
\label{lead_next_modified_activity_LRK_Da_eps0}
\end{gather}
where the concentration argument in the activity coefficients follows the notation introduced in Section~\ref{general_asymptotic_solution}.

Using the Fourier decompositions in Eq.~\eqref{fourier_decomp_lead_next}, the leading-order relations in Eq.~\eqref{c_lead_fourier_modes} become, for $n\ge1$,
\begin{gather}
\bigg[2-\Damkohler \, \crossradius(s)\ln\left(\frac{4(1-s^2)}{\epsslend^2\crossradius^2(s)}\right) \bigg]\zerothorder{c}_0(s) -\Damkohler \, \curlyI_1 \big(\crossradius\zerothorder{c}_0 ,s\big) = 
\activity_0 (s)\ln\left(\frac{4(1-s^2)}{\epsslend^2\crossradius^2(s)}\right) +\curlyI_1 \big(\activity_0 ,s\big), \nonumber \\
\zerothorder{c}_{c,n} (s)=\frac{\activity_{c,n} (s)}{n-\Damkohler \, \crossradius(s)}, \quad \zerothorder{c}_{s,n} (s)=\frac{\activity_{s,n} (s)}{n-\Damkohler \, \crossradius(s)}.
\label{c_lead_LRK_Da_eps0}
\end{gather}
The factors of $\crossradius(s)$ multiplying the reaction terms follow from the normalisation of the activity modes in Eq.~\eqref{fourier_decomp_lead_next}.

At next order, substitution of Eq.~\eqref{lead_next_modified_activity_LRK_Da_eps0} into Eq.~\eqref{c_next_fourier_modes} gives the relations below. The leading-order identities in Eq.~\eqref{c_lead_fourier_modes} have been used to replace the nonzero angular activity modes in the geometric forcing terms by their corresponding concentration modes.
\begin{gather}
\bigg[2-\Damkohler \, \crossradius(s)\ln\left(\frac{4(1-s^2)}{\epsslend^2\crossradius^2(s)} \right)\bigg] \firstorder{c}_0 (s)- \Damkohler \, \curlyI_1 \big(\crossradius\firstorder{c}_0 ,s\big) = -\frac{1}{2} \crossradius(s)\curvature(s) \zerothorder{c}_{c,1} (s) \nonumber \\
-\curlyI_2 \big(\crossradius\zerothorder{c}_{c,1} ,s\big) + \curlyI_3 \big(\crossradius\zerothorder{c}_{s,1} ,s\big), \nonumber \\
\big[1-\Damkohler \crossradius(s)\big]\firstorder{c}_{c,1} (s) = -\crossradius(s)\curlyI_4 \big(\activity_0 +\Damkohler \crossradius\zerothorder{c}_0 ,s\big) \nonumber \\
+\frac{1}{2} \crossradius(s)\curvature(s) \bigg(\ln\left[\frac{4(1-s^2)}{\epsslend^2 \crossradius^2 (s)}\right]-3\bigg) \big(\activity_0 +\Damkohler \crossradius \zerothorder{c}_0 \big), \nonumber \\
\big[n-\Damkohler \crossradius(s)\big] \firstorder{c}_{c,n} (s)= \frac{1}{2} \crossradius(s)\curvature(s)\zerothorder{c}_{c,n-1}(s) , \quad n\ge2, \nonumber \\
\big[1-\Damkohler \crossradius(s) \big] \firstorder{c}_{s,1} (s) = -\crossradius(s) \curlyI_5 \big(\activity_0 +\Damkohler \crossradius \zerothorder{c}_0 ,s\big), \nonumber \\
\big[n-\Damkohler \crossradius(s) \big]\firstorder{c}_{s,n} (s)=\frac{1}{2} \crossradius(s)\curvature(s) \zerothorder{c}_{s,n-1}(s), \quad n\ge2.
\label{c_next_LRK_Da_eps0}
\end{gather}

The algebraic angular-mode relations in Eqs.~\eqref{c_lead_LRK_Da_eps0} and \eqref{c_next_LRK_Da_eps0} contain the factors $n-\Damkohler\crossradius(s)$ for $n\ge1$. Since $0\le\crossradius(s)\le1$, imposing $\Damkohler<1$ ensures that these factors remain positive. This is a sufficient condition for unique solvability of the nonzero angular-mode relations once the zeroth Fourier modes are known, and is compatible with the assumed order-one scaling of $\Damkohler$.

The linear implicit integral equations for $\zerothorder{c}_0$ and $\firstorder{c}_0$ are solved by fixed-point (Picard) iteration, initialised with the corresponding PSA solutions ($\Damkohler=0$) from Section~\ref{PSA}. The numerical scheme is described in Appendix~\ref{appendix_LRK_algorithm}.

\section{Validation and results}\label{validation_results}
We validate the SDT predictions against prolate-spheroidal and boundary-element solutions, before examining the effects of curvature and linear reaction kinetics. The centreline integrals are evaluated using the panel-midpoint method, which has also been used for nonlocal slender-body calculations \citep{montenegrojohnson15c}. As shown in Appendix~\ref{appendix_convergence_validation_integral_operators}, the leading near-diagonal contributions are bounded and odd on smooth interior portions of the filament, and cancel between the two equal panels adjacent to an interior evaluation point. Based on the numerical comparisons in that appendix, we use $nS=256$ uniformly distributed centreline evaluation points, together with $n\Theta=360$ azimuthal evaluation points. For validation over a range of slenderness values $\epsslend$, the prolate-spheroidal series solution of \cite{michelin17} is truncated at $nT=801$. For LRK validation, the boundary-element method (BEM) uses a mesh with $(nS,n\Theta)=(101,36)$.

\begin{figure}
\centering
\begin{subfigure}[t]{0.51\linewidth}
\centering
\begin{tikzpicture}
\centering
\node[inner sep=0, anchor=south west] (img) at (0,0)
{\includegraphics[width=\linewidth]{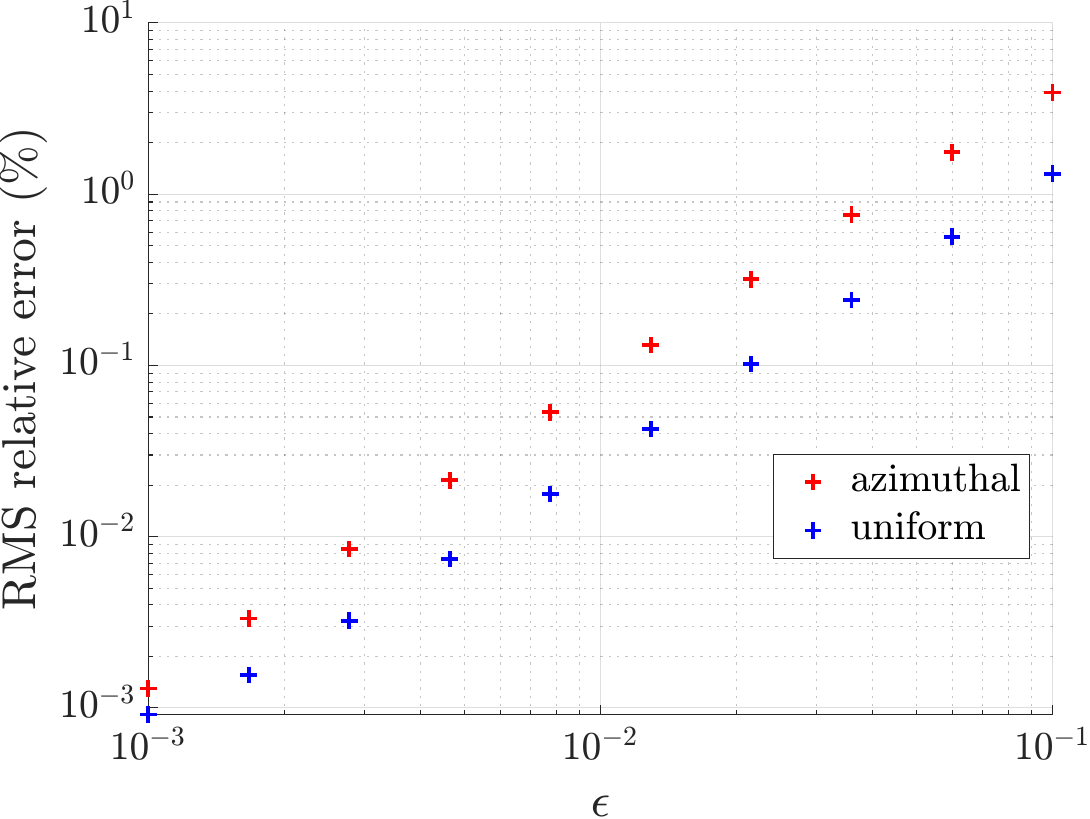}};
\node[anchor=north west, font=\footnotesize] at ([xshift=0.95cm,yshift=-0.15cm]img.north west) {(a)};
\end{tikzpicture}
\end{subfigure}
\begin{subfigure}[t]{0.47\linewidth}
\centering
\begin{tikzpicture}
\centering
\node[inner sep=0, anchor=south west] (img) at (0,0)
{\includegraphics[width=\linewidth]{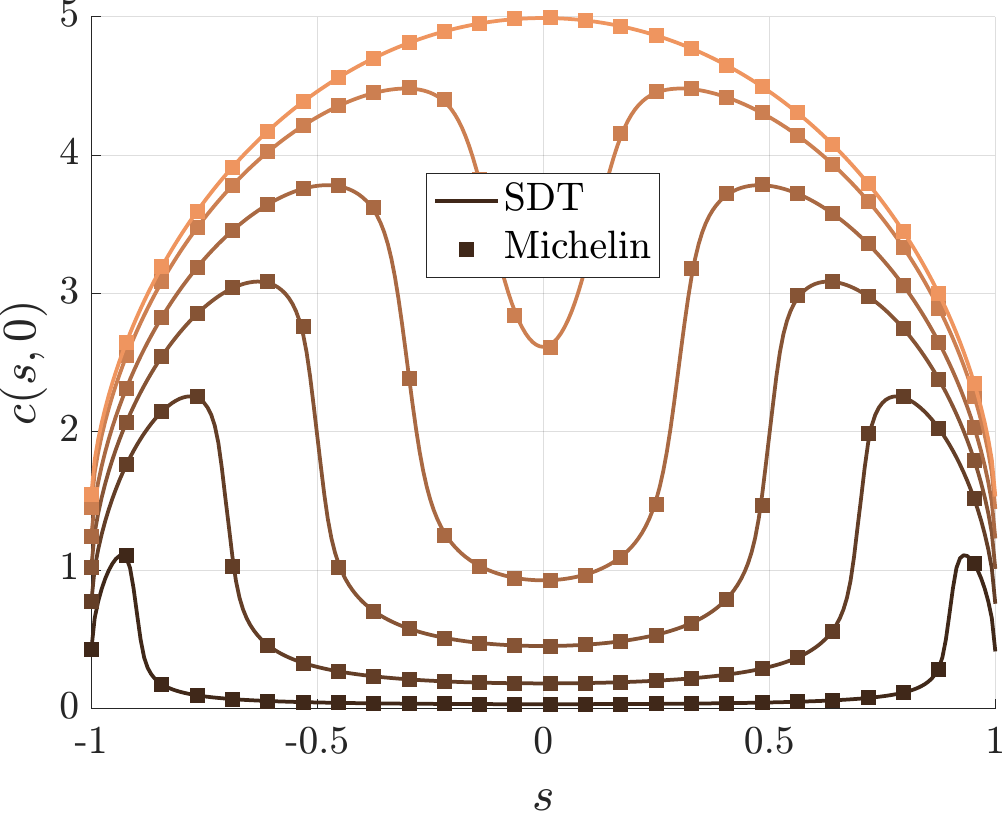}};
\node[anchor=north west, font=\footnotesize] at ([xshift=0.6cm,yshift=-0.15cm]img.north west) {(b)};
\end{tikzpicture}
\end{subfigure}
\caption{Validation of SDT against the prolate-spheroidal series solution of \cite{michelin17} under PSA. (a) RMS relative error (\%) versus slenderness $\epsslend$ for uniform activity $\activity=1$ (blue crosses) and azimuthal activity $\activity=\cos\theta$ (red crosses). (b) Surface concentration $c(s,0)$ at $\epsslend=0.01$ for saturn activity, with $\activity=1$ for $|s|>s_c$ and zero otherwise. Values $s_c=0.9$, $0.7$, $0.5$, $0.3$, $0.1$ run from dark to light, with uniform activity uppermost in orange, SDT shown by solid curves and the series solution by squares.}
\label{fig:michelin_comparison}
\end{figure}

Fig.~\ref{fig:michelin_comparison}(a) shows the root-mean-square relative error against the prolate-spheroidal series solution of \cite{michelin17}. For a straight filament with a spheroidal profile under PSA, we solve Eqs.~\eqref{c_lead_modes_PSA}--\eqref{c_next_cos_sin_modes_PSA} and reconstruct the concentration using Eq.~\eqref{fourier_decomp_lead_next}. The first-order correction vanishes for this geometry. The uniform-activity comparison reproduces the benchmark in Fig.~3(a) of \cite{katsamba20}, while the azimuthal case tests the first cosine mode. Both errors decrease with decreasing slenderness. The first omitted contributions are formally of second algebraic order, with possible logarithmic factors. Their coefficients depend on the activity pattern, so similar slopes are compatible with different error magnitudes. Henceforth, we use a slenderness of $\epsslend=0.01$ for all SDT calculations.

\begin{figure}
\centering
\begin{subfigure}[t]{0.5\linewidth}
\centering
\begin{tikzpicture}
\node[inner sep=0, anchor=south west] (img) at (0,0)
{\includegraphics[width=\linewidth]{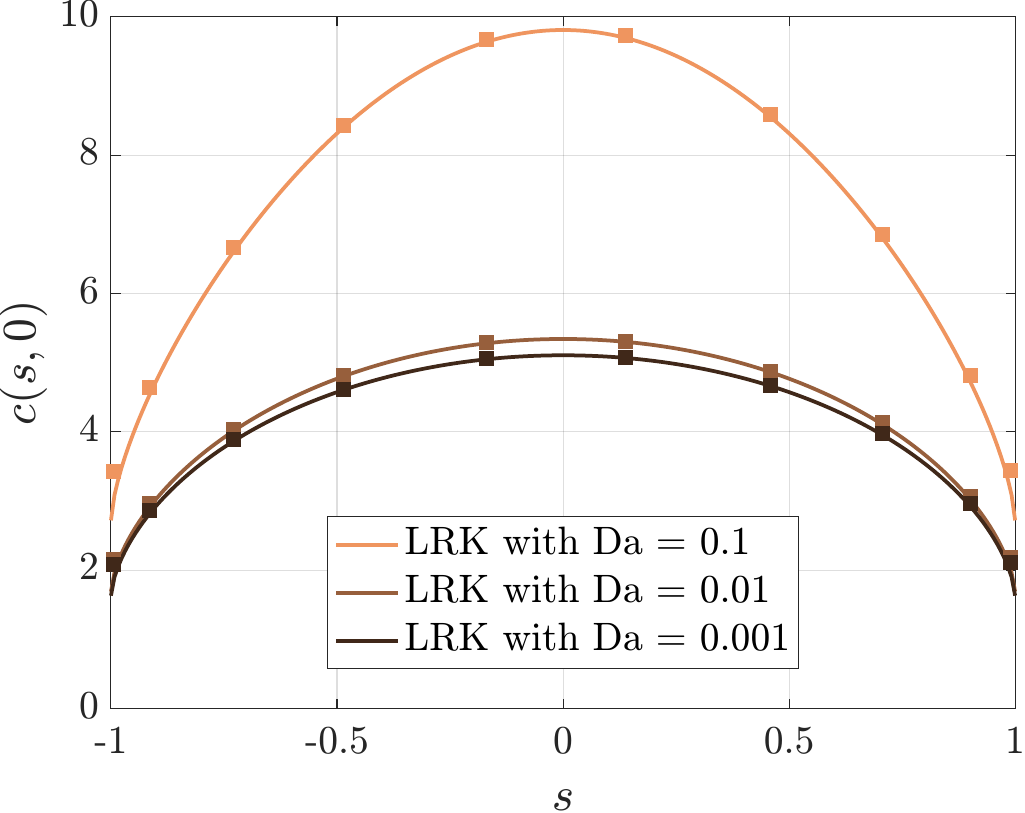}};
\node[anchor=north west, font=\footnotesize] at ([xshift=0.65cm,yshift=-0.08cm]img.north west) {(a)};
\end{tikzpicture}
\end{subfigure}
\begin{subfigure}[t]{0.49\linewidth}
\centering
\begin{tikzpicture}
\node[inner sep=0, anchor=south west] (img) at (0,0)
{\includegraphics[width=\linewidth]{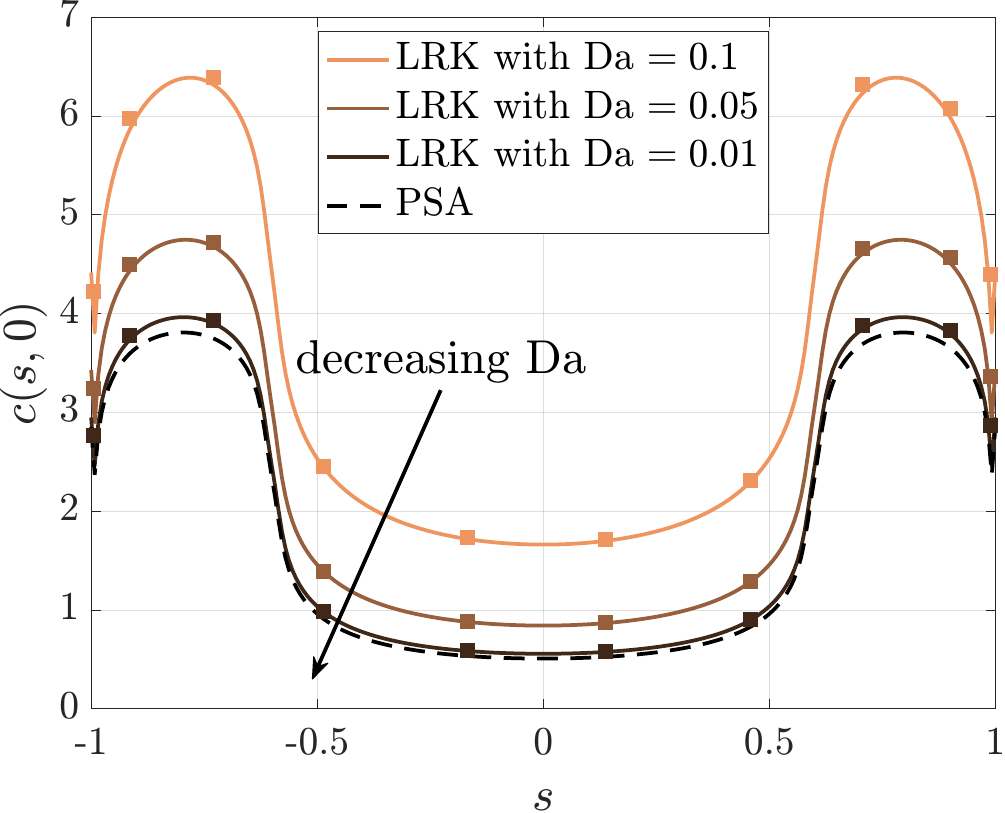}};
\node[anchor=north west, font=\footnotesize] at ([xshift=0.52cm,yshift=-1.9]img.north west) {(b)};
\end{tikzpicture}
\end{subfigure}
\caption{Validation of SDT (solid curves) against BEM (squares) for LRK surface concentration $c(s,0)$ at $\epsslend=0.01$. (a) Semicircular filament of centreline radius $R=2/\pi$ with spheroidal ends and uniform background activity. (b) Straight filament with hemispherical endcaps and saturn background activity $\activity=1$ for $|s|>0.6$ and zero otherwise. The dashed curve shows the PSA reference, approached as $\Damkohler$ decreases.}
\label{fig:LRK}
\end{figure}

Fig.~\ref{fig:michelin_comparison}(b) considers axisymmetric saturn activity on the same spheroidal geometry, with two active end regions separated by an inactive central region. For both this pattern and the saturn activity in Fig.~\ref{fig:LRK}(b), the centreline discretisations place activity discontinuities between evaluation points, consistently with Appendix~\ref{appendix_analytical_convergence_integral_operators}. Decreasing $s_c$ increases the active coverage at fixed local flux, raising the concentration over both active and inactive portions of the filament. The profiles are symmetric about $s=0$, with two maxima in the active regions and a local minimum at the centre. The nonzero concentration in the inactive region reflects diffusion from the active portions. As the inactive interval narrows, the profiles move towards the uniform-activity reference, which has a single maximum at the centre. SDT agrees closely with the prolate-spheroidal series solution at the sampled points for all coverages shown. Although the prescribed flux is discontinuous at $s=\pm s_c$, the concentration in the full diffusion problem remains continuous, with potentially singular surface gradients at these interfaces.

Fig.~\ref{fig:LRK} validates the LRK predictions against BEM for curved and chemically patterned filaments. The BEM implementation extends the prescribed-activity formulation of \cite{montenegrojohnson15a} to include linear concentration dependence in the surface flux. In panel (a), a semicircular filament with spheroidal ends and uniform background activity produces a symmetric concentration profile with a maximum at the centre. Increasing $\Damkohler$ raises the concentration through positive feedback between the local concentration and surface flux. SDT agrees closely with BEM at the sampled points for all three reaction strengths, capturing both the magnitude and spatial variation of the concentration.

Fig.~\ref{fig:LRK}(b) considers a straight filament with hemispherical endcaps and saturn background activity. The two end regions with nonzero background activity produce two concentration maxima, separated by a central minimum. Although the background activity vanishes in the central region, the concentration-dependent contribution to the flux remains present there. Increasing $\Damkohler$ raises the concentration throughout the filament while preserving the two-peak structure, with close agreement between SDT and BEM. As $\Damkohler$ decreases, the reaction contribution vanishes and the profiles approach the PSA reference, confirming the expected limiting connection.

\begin{figure}
\centering
\begin{subfigure}[t]{0.47\linewidth}
\centering
\begin{tikzpicture}
\node[inner sep=0, anchor=south west] (img) at (0,0)
{\includegraphics[width=\linewidth]{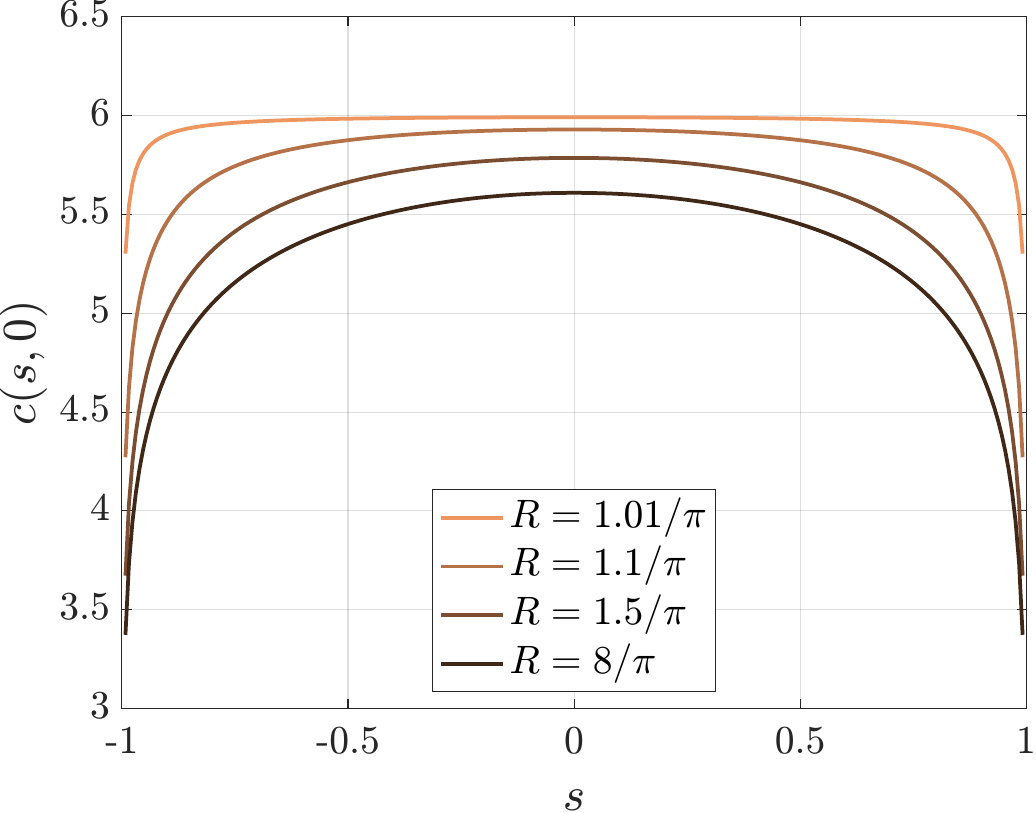}};
\node[anchor=north west, font=\footnotesize] at ([xshift=0.7cm,yshift=-0.1cm]img.north west) {(a)};
\end{tikzpicture}
\end{subfigure}
\begin{subfigure}[t]{0.47\linewidth}
\centering
\begin{tikzpicture}
\node[inner sep=0, anchor=south west] (img) at (0,0)
{\includegraphics[width=\linewidth]{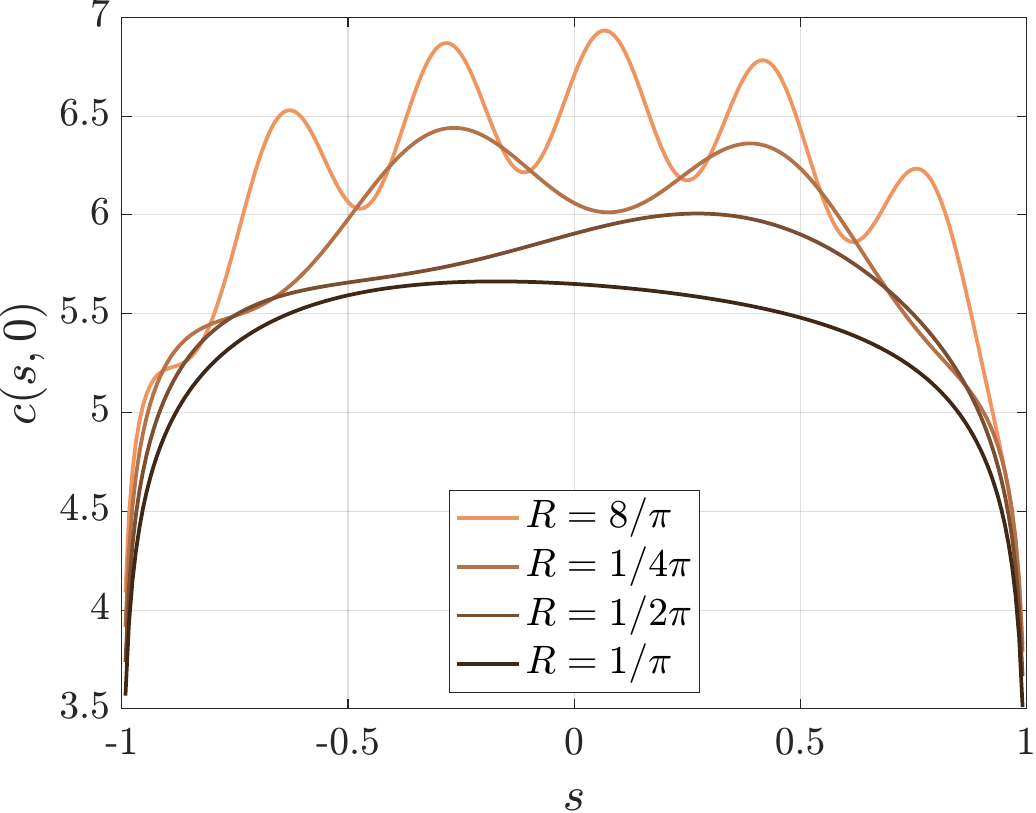}};
\node[anchor=north west, font=\footnotesize] at ([xshift=0.7cm,yshift=-0.1cm]img.north west) {(b)};
\end{tikzpicture}
\end{subfigure}
\caption{Effect of centreline geometry on the LRK surface concentration $c(s,0)$ for uniform background activity, $\Damkohler=0.01$ and $\epsslend=0.01$, with cylindrical endcaps. (a) Planar circular arcs with $a=0$, ranging from a nearly straight arc at $R=8/\pi$ to a nearly closed arc at $R=1.01/\pi$. (b) Non-planar helices with $a=1$, with decreasing $R$ increasing both curvature and the number of turns.}
\label{fig:lrk_curvature}
\end{figure}

Fig.~\ref{fig:lrk_curvature} examines how bending and winding modify the surface concentration under LRK at fixed $\Damkohler=0.01$, with uniform background activity and cylindrical endcaps. We prescribe the centreline by
\begin{gather}
\rc_{\mathrm{hel}}(s)=\frac{1}{q_a}\Big(R\cos(s/R)-R,R\sin(s/R),as\Big), \quad q_a=\sqrt{1+a^2}, \quad -1\leq s\leq1.
\label{r_helical}
\end{gather}
This parametrisation has unit arclength derivative, so the total centreline length remains fixed at 2. The curvature and torsion are $\curvature=1/Rq_a$ and $\torsion=a/Rq_a$, respectively, and the number of turns is $1/\pi R$. Thus, decreasing $R$ at fixed $a$ increases the curvature and winding, together with the torsion when $a\neq0$.

In Fig.~\ref{fig:lrk_curvature}(a), $a=0$ gives planar circular arcs. Decreasing $R$ from $8/\pi$ to $1.01/\pi$ bends the nearly straight filament into a nearly closed arc, bringing different arclength portions closer together and strengthening their nonlocal contributions to the concentration. The concentration increases and develops a broader, flatter interior profile, while remaining lower near the ends. The most curved configuration remains an open filament and is not identified with a closed-torus solution.

Fig.~\ref{fig:lrk_curvature}(b) considers non-planar helices with $a=1$. Decreasing $R$ increases the number of turns and reduces their axial separation, strengthening diffusive interactions between neighbouring turns. The concentration rises overall and develops increasingly pronounced spatial oscillations along the sampled surface line $\theta=0$. These profiles reflect both nonlocal interactions and the angular concentration variation associated with the curved, twisting geometry. Since curvature, torsion and turn separation change together, the differences cannot be attributed to local curvature alone. In both panels, the positive concentration-dependent contribution to the surface flux couples these geometric changes back into solute production.

\section{Discussion}

In this work, we developed a slender diffusion theory (SDT) for reactive filaments of arbitrary three-dimensional geometry, surface patterning, and local concentration-dependent flux. By reducing the exterior Laplace problem to an effective centreline formulation, the theory retains the nonlocal coupling between filament geometry, surface chemistry, and the surrounding concentration field while avoiding a fully resolved three-dimensional calculation. The framework is therefore not restricted to prescribed activity: it provides the asymptotic structure required to incorporate a general local reaction law $\modactiv(c,s,\theta)$, with both longitudinal and azimuthal chemical variation.

A central result of this paper concerns linear reaction kinetics at finite, order-one Damk\"ohler number.
In this distinguished regime, the concentration-dependent contribution to the flux enters at leading order. It cannot therefore be represented as a small correction to a prescribed-activity solution: the concentration generated by the entire filament feeds back nonlocally into the local reaction rate. The mean concentration modes consequently satisfy linear implicit integral equations, whereas the non-zero azimuthal modes remain algebraic once the mean field is known. This separation provides an efficient reduced description of the reaction-diffusion feedback and recovers prescribed activity continuously as $\mathrm{Da}\to0$.

The validation against prolate-spheroidal and boundary-element solutions supports both the asymptotic reduction and its numerical implementation. The results further show that bending and helical winding alter the concentration not merely through local curvature, but through the nonlocal diffusive communication between arclength-separated portions of the filament. At finite Damk\"ohler number, these geometric changes in turn modify the local reaction flux.

Mathematically, the theory may be interpreted as a reduced description of a harmonic field generated by a slender geometric support with reactive boundary conditions. The regularised centreline operators encode the corresponding Green's-function interactions and remain well defined for the piecewise-smooth activities considered here. This structure makes SDT a useful starting point for reduced-order models of chemically active, dissolving, or leaching fibres, and for future coupling to hydrodynamic, elastic, or transport models. Its computational efficiency is particularly attractive when many geometries, chemical patterns, or kinetic parameters must be explored.

The present analysis concerns diffusion-dominated, quasi-steady transport around a single slender filament in an unbounded domain. Strong confinement, near-contact interactions, advection, bulk reaction, time-dependent geometry, and multi-filament configurations require further extensions. Equally, while the general formulation accommodates nonlinear local kinetics, this paper deliberately focuses on the derivation and finite-$\mathrm{Da}$ first-order reduction. The companion paper, \emph{Slender Diffusion Theory for Reactive Fibres II: Kinetic Regimes and Analytical Reductions}, builds on the present framework to examine distinguished kinetic scalings, nonlinear reaction regimes, limiting connections, and analytical reductions. Together, the two papers establish a systematic route from local surface kinetics to tractable models for reactive slender bodies.

Finally, the present reduction also admits a potentially  useful operator interpretation. For prescribed pointwise flux $q$ on a slender filament surface $S_f$, the exterior Laplace problem defines a Neumann-to-Dirichlet map from $q$ to the resulting surface concentration. Our asymptotic equations give an angularly resolved reduced representation of this boundary response for curved filaments. In particular, they retain both the logarithmic nonlocal interactions along the centreline and the coupling of azimuthal modes induced by curvature. This is complementary to the recent analysis of an angle-averaged Neumann-to-Dirichlet map for closed thin filaments by Ohm \cite{ohm2025}, which isolates the corresponding averaged thin-filament response. We do not pursue operator estimates here, but the comparison identifies a natural point of contact between slender-body asymptotics and the analysis of boundary operators on thin domains.

This operator viewpoint also connects naturally to Steklov problems. In bounded geometries, the Dirichlet-to-Neumann operator governs the Steklov spectrum, which can exhibit non-trivial behaviour as tubular boundaries shrink \cite{chiadoPiatNazarov2020,brisson2022}. We do not address spectral asymptotics here; however, the present centreline operators may offer a useful framework for posing such questions for curved, chemically heterogeneous thin tubes.

\section*{Acknowledgments}
The authors thank Dr Ursy Makanga for valuable discussions and for identifying a minor algebraic error in the asymptotic derivation. PK and CM acknowledge funding from the Research and Innovation Foundation of the Republic of Cyprus under Contract No. EXCELLENCE/0524/0363 for the Excellence Hub project “MICROFIBRES”, awarded to PK. Generative AI tools were used  in the preparation of this manuscript to assist with minor editing, literature discovery, and review of contents. The authors assume full responsibility for all content.


\appendix
\section{Composite solution to Fourier modes}\label{appendix_fourier_modes}
\subsection{Leading-order solution}\label{appendix_leading_modal_solution}
We substitute the concentration and activity expansions in Eq.~\eqref{c_A_eps_expansion} into the composite solution in Eq.~\eqref{composite_solution_generalised}. We collect the leading algebraic order while retaining its logarithmic dependence on $\epsslend$, as in \cite{katsamba20}, to obtain
\begin{gather}
2\pi\zerothorder{c}(s,\theta)+\langle\zerothorder{c}(s)\rangle = \int_{-1}^{1}\left[ \frac{\crossradius(\sdum)\langle\zerothorder{\modactiv}(c,\sdum)\rangle}{|\bvRo(s,\sdum)|} -\frac{\crossradius(s)\langle\zerothorder{\modactiv}(c,s)\rangle}{|\sdum-s|} \right]\dd\sdum \nonumber \\
+\crossradius(s)\langle\zerothorder{\modactiv}(c,s)\rangle \ln\left(\frac{2(1-s^2)}{\epsslend^2 \crossradius^2(s)}\right) -\crossradius(s)\int_{-\pi}^{\pi} \zerothorder{\modactiv}(c,s,\thetadum) \ln\left[1-\cos(\theta-\thetadum)\right]\dd\thetadum,
\label{appendix_c_lead_1}
\end{gather}
where the brackets denote integration over the azimuthal angle,
\begin{gather}
\langle f(s)\rangle\equiv \int_{-\pi}^{\pi}f(s,\thetadum)\dd\thetadum.
\label{appendix_average_operator_defn}
\end{gather}
In the activity coefficients, the argument $c$ is retained as compact notation for the concentration dependence inherited from the reaction law. Their dependence on $\zerothorder{c}$ and $\firstorder{c}$ is determined by the chosen kinetics and parameter scalings, with each activity coefficient containing the concentration terms required at its corresponding order.

We now use the Fourier decompositions in the torsion-corrected angle $\thetamode$ given in Eq.~\eqref{fourier_decomp_lead_next}, following the modal framework of \cite{katsamba22}. The angular integrals select the zeroth Fourier modes, giving
\begin{gather}
\crossradius(s)\langle\zerothorder{\modactiv}(c,s)\rangle=\zerothorder{\modactiv}_0 (c,s), \quad \langle\zerothorder{c}(s)\rangle = \zerothorder{c}_0 (s),
\label{appendix_fourier_decomp_lead_zeroth_simplification}
\end{gather}
so that Eq.~\eqref{appendix_c_lead_1} becomes
\begin{gather}
2\zerothorder{c}_0 (s) +\sum_{n=1}^{\infty} \Big[ \zerothorder{c}_{c,n} (s)\cos\big(n\theta_m (s,\theta)\big) +\zerothorder{c}_{s,n} (s)\sin\big(n\theta_m (s,\theta)\big) \Big] \nonumber \\
= \int_{-1}^{1} \bigg[ \frac{\zerothorder{\modactiv}_0 (c,\sdum)}{|\bvRo(s,\sdum)|} -\frac{\zerothorder{\modactiv}_0 (c,s)}{|\sdum-s|} \bigg]\dd\sdum +\zerothorder{\modactiv}_0 (c,s) \ln\left(\frac{4(1-s^2)}{\epsslend^2 \crossradius^2(s)}\right) \nonumber \\
+\sum_{n=1}^{\infty} \frac{1}{n} \Big[ \zerothorder{\modactiv}_{c,n} (c,s)\cos\big(n\theta_m (s,\theta)\big) +\zerothorder{\modactiv}_{s,n} (c,s)\sin\big(n\theta_m (s,\theta)\big) \Big],
\label{appendix_c_lead_2}
\end{gather}
where the logarithmic angular integrals have been evaluated using
\begin{gather}
\int_{-\pi}^{\pi} \ln\left[1-\cos(\theta-\thetadum)\right]\dd\thetadum =-2\pi\ln2, \nonumber \\
\int_{-\pi}^{\pi} \cos\big(n\theta_m(s,\thetadum)\big) \ln\left[1-\cos(\theta-\thetadum)\right]\dd\thetadum =-\frac{2\pi}{n} \cos\big(n\theta_m(s,\theta)\big), \nonumber \\
\int_{-\pi}^{\pi} \sin\big(n\theta_m(s,\thetadum)\big) \ln\left[1-\cos(\theta-\thetadum)\right]\dd\thetadum =-\frac{2\pi}{n} \sin\big(n\theta_m(s,\theta)\big),
\label{appendix_log_integrals}
\end{gather}
with $n\ge1$ in the last two identities. These follow from trigonometric identities and the logarithmic integral relations given in \cite{gradshteyn07}. Equating the constant, cosine and sine modes in Eq.~\eqref{appendix_c_lead_2} yields the modal relations stated in Eq.~\eqref{c_lead_fourier_modes}, with the centreline integral written in terms of $\curlyI_1$ defined in Eq.~\eqref{integral_operators}.

For prescribed activity, the zeroth-mode relation in Eq.~\eqref{c_lead_fourier_modes} recovers the azimuthally integrated leading-order concentration of \cite{katsamba20}. The same leading-order relationships between concentration and activity modes appear in \cite{katsamba22}. The present formulation preserves this modal structure while allowing the activity to depend on the local concentration, with the chosen reaction law determining the coupling between the concentration and activity coefficients.


\subsection{Next-order solution}\label{appendix_next_modal_solution}
We substitute the expansions in Eq.~\eqref{c_A_eps_expansion} into the composite solution in Eq.~\eqref{composite_solution_generalised} and collect the first algebraic correction, retaining its logarithmic dependence on $\epsslend$. As in Section~\ref{composite_solution}, the common parts are subtracted from the corresponding outer kernels before integration along the centreline, even when their contributions are displayed separately. Dividing out the overall factor of $\epsslend$ gives
\begin{gather}
2\pi\firstorder{c}(s,\theta)+\langle\firstorder{c}(s)\rangle= \int_{-1}^{1} \left[\frac{\crossradius(\sdum)\langle\firstorder{\modactiv}(c,\sdum)\rangle}{|\bvRo(s,\sdum)|} -\frac{\crossradius(s)\langle\firstorder{\modactiv}(c,s)\rangle}{|\sdum-s|}\right] \dd\sdum \nonumber \\
+\crossradius(s)\langle\firstorder{\modactiv}(c,s)\rangle \ln\left(\frac{2(1-s^2)}{\epsslend^2 \crossradius^2(s)}\right) -\crossradius(s)\int_{-\pi}^{\pi} \firstorder{\modactiv}(c,s,\thetadum)\ln\left[1-\cos(\theta-\thetadum)\right]\dd\thetadum \nonumber \\
+\frac{1}{2} \crossradius^2 (s)\curvature(s)\cos\thetamode \langle\zerothorder{\modactiv}(c,s)\rangle \left[ \ln\left(\frac{2(1-s^2)}{\epsslend^2 \crossradius^2 (s)}\right)-2\right] \nonumber \\
-\frac{1}{2} \crossradius^2 (s)\curvature(s)\left[ \ln\left(\frac{2(1-s^2)}{\epsslend^2 \crossradius^2 (s)}\right)+2\right]\int_{-\pi}^{\pi} \zerothorder{\modactiv}(c,s,\thetadum)\cos\theta_m (s,\thetadum)\dd\thetadum \nonumber \\
-\frac{1}{2} \crossradius^2 (s)\curvature(s) \cos\thetamode \int_{-\pi}^{\pi} \zerothorder{\modactiv}(c,s,\thetadum)\ln\left[1-\cos(\theta-\thetadum)\right] \dd\thetadum \nonumber \\
+\frac{1}{2} \crossradius^2 (s)\curvature(s)\int_{-\pi}^{\pi} \zerothorder{\modactiv}(c,s,\thetadum)\cos\theta_m (s,\thetadum)\ln\left[1-\cos(\theta-\thetadum)\right] \dd\thetadum \nonumber \\
-\frac{1}{2} \crossradius(s)\curvature(s) \cos\thetamode \langle\zerothorder{c}(s)\rangle \nonumber \\
+\frac{1}{2} \crossradius(s)\curvature(s)\left[ \ln\left(\frac{2(1-s^2)}{\epsslend^2 \crossradius^2(s)}\right)-1\right]\int_{-\pi}^{\pi} \zerothorder{c}(s,\thetadum)\cos\theta_m (s,\thetadum)\dd\thetadum \nonumber \\
-\frac{1}{2} \crossradius(s)\curvature(s)\int_{-\pi}^{\pi} \zerothorder{c}(s,\thetadum)\cos\theta_m (s,\thetadum)\ln\left[1-\cos(\theta-\thetadum)\right]\dd\thetadum \nonumber \\
-\int_{-1}^{1} \frac{\crossradius(\sdum)}{|\bvRo(s,\sdum)|} \int_{-\pi}^{\pi} \zerothorder{\modactiv}(c,\sdum,\thetadum)\left[\crossradius(\sdum)\curvature(\sdum)\cos\dthetaprime+\frac{\bvRo}{|\bvRo|^2}\cdot\Deltaerhorho \right] \dd\thetadum\dd \sdum \nonumber \\
+\frac{1}{2} \int_{-1}^{1}\frac{\crossradius^2 (s)\curvature(s)}{|\sdum-s|}\int_{-\pi}^{\pi} \zerothorder{\modactiv}(c,s,\thetadum)\left[\cos\theta_m (s,\thetadum)-\cos\theta_m (s,\theta)\right]\dd\thetadum\dd\sdum \nonumber \\
+\int_{-1}^{1} \frac{\crossradius(\sdum)}{|\bvRo(s,\sdum)|^3} \int_{-\pi}^{\pi} \zerothorder{c}(\sdum,\thetadum)\,\bvRo(s,\sdum)\cdot\erho(\sdum,\thetadum) \dd\thetadum\dd\sdum \nonumber \\
-\frac{1}{2} \int_{-1}^{1} \frac{\crossradius(s)\curvature(s)}{|\sdum-s|} \int_{-\pi}^{\pi} \zerothorder{c}(s,\thetadum)\cos\theta_m (s,\thetadum) \dd \thetadum \dd \sdum.
\label{appendix_c_next_1}
\end{gather}

The final term in Eq.~\eqref{appendix_c_next_1} arises from subtracting the common part of the double-layer kernel in Eq.~\eqref{common_K2}, as discussed in Section~\ref{common_parts}. It cancels the local singularity in the preceding outer double-layer contribution. This subtraction applies to both prescribed and concentration-dependent activity.

We now use the decompositions of Eq.~\eqref{fourier_decomp_lead_next} and obtain $\langle\firstorder{c}(s)\rangle=\firstorder{c}_0 (s)$, $\crossradius(s)\langle\firstorder{\modactiv}(c,s)\rangle=\firstorder{\modactiv}_0 (c,s)$ and after considering Eq.~\eqref{appendix_log_integrals} we derive the identity
\begin{gather}
\int_{-\pi}^{\pi} f^{(k)} (c,s,\thetadum)\cos\theta_m (s,\thetadum)\ln\left[1-\cos(\theta-\thetadum)\right]\dd\thetadum 
= -f^{(k)}_{0} (c,s)\cos\thetamode-\frac{1}{2} f^{(k)}_{c,1} (c,s)\ln2 \nonumber \\
-\frac{1}{2} \sum_{n=2}^\infty \frac{1}{n-1} \bigg[f^{(k)}_{c,n} (c,s)\cos\big(\Theta_{n-1} (s,\theta)\big)+ f^{(k)}_{s,n} (c,s)\sin\big(\Theta_{n-1} (s,\theta)\big)\bigg] \nonumber \\
-\frac{1}{2} \sum_{n=1}^\infty \frac{1}{n+1} \bigg[f^{(k)}_{c,n} (c,s)\cos\big(\Theta_{n+1} (s,\theta)\big)+ f^{(k)}_{s,n} (c,s)\sin\big(\Theta_{n+1} (s,\theta)\big)\bigg],
\label{appendix_f_cos_log_integral}
\end{gather}
where $f^{(k)}$ denotes either $c^{(k)}(s,\thetadum)$ or $\crossradius(s)\modactiv^{(k)}(c,s,\thetadum)$. Its coefficients are those in the Fourier expansion of $2\pi f^{(k)}$, with the normalisation of Eq.~\eqref{fourier_decomp_lead_next}. They therefore coincide with the concentration modes in the first case and the activity modes in the second, since the latter already include the factor $\crossradius(s)$. The identity follows from the product formulas for $\cos a\cos b$ and $\sin a\cos b$, together with Eq.~\eqref{appendix_log_integrals}. For compactness in the following expression, we use $\Theta_n(s,\theta)=n\thetamode$.

Therefore, we express the next-order result in terms of Fourier modes as
\begin{gather}
2\firstorder{c}_0 (s)+\sum\limits_{n=1}^{\infty} \Big[\firstorder{c}_{c,n} (s)\cos\big(\Theta_n (s,\theta)\big)+\firstorder{c}_{s,n} (s)\sin\big(\Theta_n (s,\theta)\big)\Big]= \nonumber \\
\int_{-1}^{1} \bigg[ \frac{\firstorder{\modactiv}_0 (c,\sdum)}{|\bvRo(s,\sdum)|} - \frac{\firstorder{\modactiv}_0 (c,s)}{|\sdum-s|} \bigg]\dd\sdum +\firstorder{\modactiv}_0 (c,s)\ln\left(\frac{4(1-s^2)}{\epsslend^2 \crossradius^2(s)}\right) \nonumber \\
+\sum\limits_{n=1}^{\infty} \frac{1}{n} \Big[\firstorder{\modactiv}_{c,n} (c,s)\cos\big(\Theta_n (s,\theta)\big)+\firstorder{\modactiv}_{s,n} (c,s)\sin\big(\Theta_n (s,\theta)\big)\Big] \nonumber \\
+ \frac{1}{2} \crossradius(s) \curvature(s) \cos\thetamode\left(\ln\left[\frac{4(1-s^2)}{\epsslend^2\crossradius^2(s)}\right]-3\right)\zerothorder{\modactiv}_0 (c,s) \nonumber \\
-\frac{1}{4} \crossradius(s) \curvature(s) \left(\ln\left[\frac{4(1-s^2)}{\epsslend^2\crossradius^2 (s)}\right]+2\right) \zerothorder{\modactiv}_{c,1} (c,s) +\frac{1}{4} \crossradius(s) \curvature(s) \left(\ln\left[\frac{4(1-s^2)}{\epsslend^2\crossradius^2(s)}\right]-1\right) \zerothorder{c}_{c,1} (s) \nonumber \\
+\frac{1}{2} \crossradius(s)\curvature(s) \cos\thetamode \sum\limits_{n=1}^{\infty} \frac{1}{n} \bigg[\zerothorder{\modactiv}_{c,n} (c,s)\cos\big(\Theta_n (s,\theta)\big)+\zerothorder{\modactiv}_{s,n} (c,s)\sin\big(\Theta_n (s,\theta)\big)\bigg] \nonumber \\
-\frac{1}{4} \crossradius(s)\curvature(s) \sum\limits_{n=2}^{\infty} \frac{1}{n-1} \bigg[\zerothorder{\modactiv}_{c,n} (c,s)\cos\big(\Theta_{n-1} (s,\theta)\big)+\zerothorder{\modactiv}_{s,n} (c,s)\sin\big(\Theta_{n-1} (s,\theta)\big)\bigg] \nonumber \\
-\frac{1}{4} \crossradius(s)\curvature(s) \sum\limits_{n=1}^{\infty} \frac{1}{n+1} \bigg[\zerothorder{\modactiv}_{c,n} (c,s)\cos\big(\Theta_{n+1} (s,\theta)\big)+\zerothorder{\modactiv}_{s,n} (c,s)\sin\big(\Theta_{n+1} (s,\theta)\big)\bigg] \nonumber \\
+\frac{1}{4} \crossradius(s)\curvature(s) \sum\limits_{n=2}^{\infty} \frac{1}{n-1} \bigg[\zerothorder{c}_{c,n} (s)\cos\big(\Theta_{n-1} (s,\theta)\big)+\zerothorder{c}_{s,n} (s)\sin\big(\Theta_{n-1} (s,\theta) \big) \bigg] \nonumber \\
+\frac{1}{4} \crossradius(s)\curvature(s) \sum\limits_{n=1}^{\infty} \frac{1}{n+1} \bigg[\zerothorder{c}_{c,n} (s)\cos\big(\Theta_{n+1} (s,\theta)\big)+\zerothorder{c}_{s,n} (s)\sin\big(\Theta_{n+1} (s,\theta)\big)\bigg] \nonumber \\
-\frac{1}{2} \int_{-1}^{1}\bigg( \frac{\crossradius (\sdum)\curvature(\sdum)\zerothorder{\modactiv}_{c,1} (c,\sdum)}{|\bvRo|} -\frac{\crossradius (\sdum)\bvRo\cdot\norhat(\sdum)\zerothorder{\modactiv}_{c,1} (c,\sdum)}{|\bvRo|^3 } -\frac{\crossradius (s)\curvature(s)\zerothorder{\modactiv}_{c,1} (c,s)}{2|\sdum-s|} \bigg)\dd \sdum \nonumber \\
-\crossradius(s)\cos\thetamode \int_{-1}^{1}\bigg( \frac{\bvRo\cdot\norhat(s)\zerothorder{\modactiv}_0 (c,\sdum)}{ |\bvRo|^3 } +\frac{\curvature(s)\zerothorder{\modactiv}_0 (c,s)}{2|\sdum-s|} \bigg)\dd \sdum \nonumber \\
-\crossradius(s)\sin\thetamode \int_{-1}^{1} \frac{\bvRo\cdot\binorhat(s)\zerothorder{\modactiv}_0 (c,\sdum)}{ |\bvRo|^3 } \dd\sdum +\frac{1}{2} \int_{-1}^{1} \frac{\crossradius (\sdum)\bvRo\cdot\binorhat(\sdum)\zerothorder{\modactiv}_{s,1} (c,\sdum)}{ |\bvRo|^3 } \dd\sdum \nonumber \\
+\frac{1}{2} \int_{-1}^{1} \bigg( \frac{\crossradius (\sdum)\bvRo\cdot\norhat(\sdum)\zerothorder{c}_{c,1} (\sdum)}{|\bvRo|^3 } -\frac{\crossradius (s)\curvature(s)\zerothorder{c}_{c,1} (s)}{2|\sdum-s|} \bigg)\dd\sdum +\frac{1}{2} \int_{-1}^{1} \frac{\crossradius (\sdum)\bvRo\cdot\binorhat(\sdum)\zerothorder{c}_{s,1} (\sdum)}{|\bvRo|^3} \dd\sdum.
\label{appendix_c_next_2}
\end{gather}
We apply the trigonometric product formulas for $\cos a\cos b$ and $\sin a\cos b$ to the sum multiplied by $\cos\thetamode$ in Eq.~\eqref{appendix_c_next_2}. Using the leading-order modal relations in Eq.~\eqref{c_lead_fourier_modes}, we express the nonzero concentration modes in terms of the activity modes and reindex the sums to collect each angular harmonic. For each harmonic $n\ge1$, the contributions involving activity mode $n+1$ cancel. For $n\ge2$, the remaining local curvature coupling involves activity mode $n-1$.

The local subtraction terms in the two integrals involving $\norhat(\sdum)$ also cancel because $\zerothorder{c}_{c,1}(s)=\zerothorder{\modactiv}_{c,1}(c,s)$. Combining the remaining centreline integrals and collecting the zeroth and first harmonics separately gives
\begin{gather}
2\firstorder{c}_0 (s)+\sum_{n=1}^{\infty} \Big[\firstorder{c}_{c,n} (s)\cos\big(n\theta_m (s,\theta)\big)+\firstorder{c}_{s,n} (s)\sin\big(n\theta_m (s,\theta)\big)\Big]= \nonumber \\
\int_{-1}^{1} \bigg[ \frac{\firstorder{\modactiv}_0 (c,\sdum)}{|\bvRo(s,\sdum)|} - \frac{\firstorder{\modactiv}_0 (c,s)}{|\sdum-s|} \bigg]\dd\sdum +\firstorder{\modactiv}_0 (c,s)\ln\left(\frac{4(1-s^2)}{\epsslend^2 \crossradius^2(s)}\right) \nonumber \\
+\sum_{n=1}^{\infty} \frac{1}{n} \Big[\firstorder{\modactiv}_{c,n} (c,s)\cos\big(n\theta_m (s,\theta)\big)+\firstorder{\modactiv}_{s,n} (c,s)\sin\big(n\theta_m (s,\theta)\big)\Big] \nonumber \\
+ \frac{1}{2} \crossradius(s)\curvature(s)\cos\thetamode\left(\ln\left[\frac{4(1-s^2)}{\epsslend^2\crossradius^2(s)}\right]-3\right)\zerothorder{\modactiv}_0 (c,s) -\frac{1}{2} \crossradius(s)\curvature(s)\zerothorder{\modactiv}_{c,1} (c,s) \nonumber \\
+\frac{1}{2} \crossradius(s)\curvature(s) \sum_{n=2}^{\infty} \frac{1}{n(n-1)} \bigg[\zerothorder{\modactiv}_{c,n-1} (c,s)\cos\big(n\theta_m (s,\theta)\big)+\zerothorder{\modactiv}_{s,n-1} (c,s)\sin\big(n\theta_m (s,\theta)\big)\bigg] \nonumber \\
-\int_{-1}^{1} \bigg( \frac{\crossradius (\sdum)\curvature(\sdum)\zerothorder{\modactiv}_{c,1} (c,\sdum)}{2|\bvRo|} -\frac{\crossradius (\sdum)\bvRo\cdot\norhat(\sdum)\zerothorder{\modactiv}_{c,1} (c,\sdum)}{|\bvRo|^3 } \bigg)\dd \sdum \nonumber \\
-\crossradius(s)\cos\thetamode \int_{-1}^{1}\bigg( \frac{\bvRo\cdot\norhat(s)\zerothorder{\modactiv}_0 (c,\sdum)}{ |\bvRo|^3 } +\frac{\curvature(s)\zerothorder{\modactiv}_0 (c,s)}{2|\sdum-s|} \bigg)\dd \sdum \nonumber \\
-\crossradius(s)\sin\thetamode \int_{-1}^{1} \frac{\bvRo\cdot\binorhat(s)\zerothorder{\modactiv}_0 (c,\sdum)}{ |\bvRo|^3 } \dd\sdum + \int_{-1}^{1} \frac{\crossradius (\sdum)\bvRo\cdot\binorhat(\sdum)\zerothorder{\modactiv}_{s,1} (c,\sdum)}{ |\bvRo|^3 } \dd\sdum.
\label{appendix_c_next_3}
\end{gather}
Next by using the orthogonality of trigonometric function we can distinguish the modal equations as stated in Eq.~\eqref{c_next_fourier_modes} with the integral operators of Eq.~\eqref{integral_operators}.

\section{Convergence and validation of the integral operators}\label{appendix_convergence_validation_integral_operators}
This appendix gives sufficient conditions for convergence of the centreline integrals defining $\curlyI_1$--$\curlyI_5$ in Eq.~\eqref{integral_operators}, and validates their direct numerical evaluation. We first show that their apparent near-diagonal singularities cancel and give sufficient conditions for convergence of the resulting integrals. We then derive independent analytical and semi-analytical reference solutions for the five operators, which are used to assess the accuracy and computational cost of the trapezium, panel-midpoint and Gauss--Legendre discretisations.

\subsection{Analytical convergence}\label{appendix_analytical_convergence_integral_operators}

To examine the behaviour of the integrands near the diagonal $\sdum=s$, we set $q=\sdum-s$ and expand the geometric quantities about the evaluation point $s$. Repeated application of the Serret--Frenet relations in Eq.~\eqref{serret_frenet_eqns} gives
\begin{gather}
\bvRo(s,\sdum)=-q\tanhat-\frac{q^2}{2}\curvature\norhat+\frac{q^3}{6}\left[\curvature^2\tanhat-\curvature^\prime\norhat-\curvature\torsion\binorhat\right]+\curlyO(q^4), \nonumber \\
\norhat(\sdum)=\norhat+q\left[-\curvature\tanhat+\torsion\binorhat\right]+\frac{q^2}{2}\left[-\curvature^\prime\tanhat-\left(\curvature^2+\torsion^2\right)\norhat+\torsion^\prime\binorhat\right]+\curlyO(q^3), \nonumber \\
\binorhat(\sdum)=\binorhat-q\torsion\norhat+\frac{q^2}{2}\left[\curvature\torsion\tanhat-\torsion^\prime\norhat-\torsion^2\binorhat\right]+\curlyO(q^3).
\label{appendix_R0_n_b_asymptotic_relations}
\end{gather}
Consequently,
\begin{gather}
\frac{1}{|\bvRo(s,\sdum)|}=\frac{1}{|q|}+\curlyO(|q|), \quad \frac{\bvRo(s,\sdum)\cdot\norhat(s)}{|\bvRo(s,\sdum)|^3}=-\frac{\curvature}{2|q|}-\frac{\curvature^\prime}{6}\sign{q}+\curlyO(|q|), \nonumber \\
\frac{\bvRo(s,\sdum)\cdot\norhat(\sdum)}{|\bvRo(s,\sdum)|^3}=\frac{\curvature}{2|q|}+\frac{\curvature^\prime}{3}\sign{q}+\curlyO(|q|), \nonumber \\
\frac{\bvRo(s,\sdum)\cdot\binorhat(s)}{|\bvRo(s,\sdum)|^3}=\frac{\bvRo(s,\sdum)\cdot\binorhat(\sdum)}{|\bvRo(s,\sdum)|^3}=-\frac{\curvature\torsion}{6}\sign{q}+\curlyO(|q|).
\label{appendix_reciprocal_asymptotic_relations}
\end{gather}
All geometric quantities written without an explicit argument on the right-hand sides of Eqs.~\eqref{appendix_R0_n_b_asymptotic_relations} and \eqref{appendix_reciprocal_asymptotic_relations} are evaluated at $s$. We assume that the centreline is smooth and non-self-intersecting, so that the only possible singularity of the geometric kernels occurs at $\sdum=s$.

The scalar argument $f$ contains the relevant dependence on the filament profile, activity and, for concentration-dependent kinetics, concentration. We allow $f$ to be piecewise twice continuously differentiable, with finitely many interior interfaces at which its value or derivatives may jump. We assume finite one-sided values and first derivatives at these interfaces, together with integrability over the filament. At an interior evaluation point $s$ lying on a smooth portion, the required conditions are
\begin{gather}
f\in L^1(-1,1), \quad f\in C^2(s-\delta,s+\delta), \quad 0<\delta<1-|s|,
\label{appendix_integral_operator_interior_regularity}
\end{gather}
where the neighbourhood is chosen to contain no interface. Thus, smoothness is required locally around the evaluation point and does not exclude jumps elsewhere along the centreline. The local expansion is
\begin{gather}
f(\sdum)=f(s)+qf^\prime(s)+\curlyO(q^2), \quad q=\sdum-s.
\label{appendix_f_local_expansion}
\end{gather}

For $\curlyI_1$, substitution of Eqs.~\eqref{appendix_reciprocal_asymptotic_relations} and \eqref{appendix_f_local_expansion} gives
\begin{gather}
\frac{f(\sdum)}{|\bvRo(s,\sdum)|}-\frac{f(s)}{|q|}=\sign{q}f^\prime(s)+\curlyO(|q|).
\label{appendix_I1_integrand_asymptotic}
\end{gather}
For $\curlyI_2$, expanding the source curvature consistently gives
\begin{gather}
\left[\frac{\curvature(\sdum)}{2|\bvRo(s,\sdum)|}-\frac{\bvRo(s,\sdum)\cdot\norhat(\sdum)}{|\bvRo(s,\sdum)|^3}\right]f(\sdum)=\frac{\curvature^\prime(s)f(s)}{6}\sign{q}+\curlyO(|q|).
\label{appendix_I2_integrand_asymptotic}
\end{gather}
The integrands of $\curlyI_3$ and $\curlyI_5$ have the same leading local behaviour,
\begin{gather}
\frac{\bvRo(s,\sdum)\cdot\binorhat(\sdum)}{|\bvRo(s,\sdum)|^3}f(\sdum)=-\frac{\curvature(s)\torsion(s)f(s)}{6}\sign{q}+\curlyO(|q|), \nonumber \\
\frac{\bvRo(s,\sdum)\cdot\binorhat(s)}{|\bvRo(s,\sdum)|^3}f(\sdum)=-\frac{\curvature(s)\torsion(s)f(s)}{6}\sign{q}+\curlyO(|q|).
\label{appendix_I3_I5_integrand_asymptotic}
\end{gather}
Finally, for $\curlyI_4$,
\begin{gather}
\frac{\bvRo(s,\sdum)\cdot\norhat(s)}{|\bvRo(s,\sdum)|^3}f(\sdum)+\frac{\curvature(s)f(s)}{2|q|}=-\left[\frac{\curvature(s)f^\prime(s)}{2}+\frac{\curvature^\prime(s)f(s)}{6}\right]\sign{q}+\curlyO(|q|).
\label{appendix_I4_integrand_asymptotic}
\end{gather}
The apparent singularities therefore cancel in the complete integrands. All five integrands are locally bounded at smooth interior evaluation points, although their one-sided limits may differ. At interfaces away from the evaluation point, the geometric kernels are regular, so finite jumps in $f$ do not prevent convergence.

For $\curlyI_1$ and $\curlyI_4$, we exclude evaluation points where $f$ jumps, but allow derivative jumps when $f$ remains continuous. The bounded kernels of $\curlyI_2$, $\curlyI_3$ and $\curlyI_5$ permit evaluation at jumps, provided $f$ is integrable.

When evaluating at $s=\pm1$, we additionally require finite endpoint values and the one-sided behaviour
\begin{gather}
f(\sdum)-f(-1)=\curlyO\left((\sdum+1)^\alpha\right), \quad \sdum\to-1^+, \nonumber \\
f(\sdum)-f(1)=\curlyO\left((1-\sdum)^\alpha\right), \quad \sdum\to1^-, \quad 0<\alpha\leq1.
\label{appendix_integral_operator_endpoint_regularity}
\end{gather}
Near the endpoints, the complete integrands of $\curlyI_1$ and $\curlyI_4$ are $\curlyO(|q|^{\alpha-1})$, which is integrable since $\alpha>0$. The other three integrands remain bounded. Under the stated conditions, all five integrals therefore converge absolutely, with subtraction terms combined inside the integrands, and require no principal-value interpretation.

Endpoint evaluation of the modal relations also depends on the logarithmic factor
\begin{gather}
\ln\left[\frac{4(1-s^2)}{\epsslend^2\crossradius^2(s)}\right],
\label{appendix_log_term}
\end{gather}
appearing in Eqs.~\eqref{c_lead_fourier_modes} and \eqref{c_next_fourier_modes}. For the cylindrical profile, $\crossradius(s)=1$, this factor diverges as $s\to\pm1$, so we evaluate the modal relations only for $s\in(-1,1)$, while the source integrals still cover the full interval $[-1,1]$. For the spheroidal and hemispherical-ended profiles, $\crossradius^2(s)$ has the same linear endpoint decay as $1-s^2$, giving a finite limit of the logarithmic factor. If the prescribed activity is bounded and smooth near the tips, its profile-weighted Fourier modes satisfy Eq.~\eqref{appendix_integral_operator_endpoint_regularity} with at least $\alpha=1/2$. Arguments involving the concentration must also satisfy the stated endpoint conditions.

These conditions admit piecewise-smooth prescribed activities, including Janus activities with finite jumps. Numerical integration can be performed separately on the smooth portions, with interfaces placed at panel boundaries. Alternatively, a discontinuous activity may be approximated by a smooth tanh transition with a specified width. Numerical convergence should then be checked at fixed transition width, with the transition adequately resolved, before assessing sensitivity to that width. The convergence results established here concern the centreline integral operators and do not establish uniform validity of the asymptotic concentration approximation across an activity interface.

\subsection{Numerical validation against reference solutions}\label{appendix_numerical_validation_integral_operators}
\begin{figure}[htbp]
\centering
\begin{subfigure}[t]{0.495\linewidth}
\centering
\begin{tikzpicture}
\node[inner sep=0, anchor=south west] (img) at (0,0)
{\includegraphics[width=\linewidth]{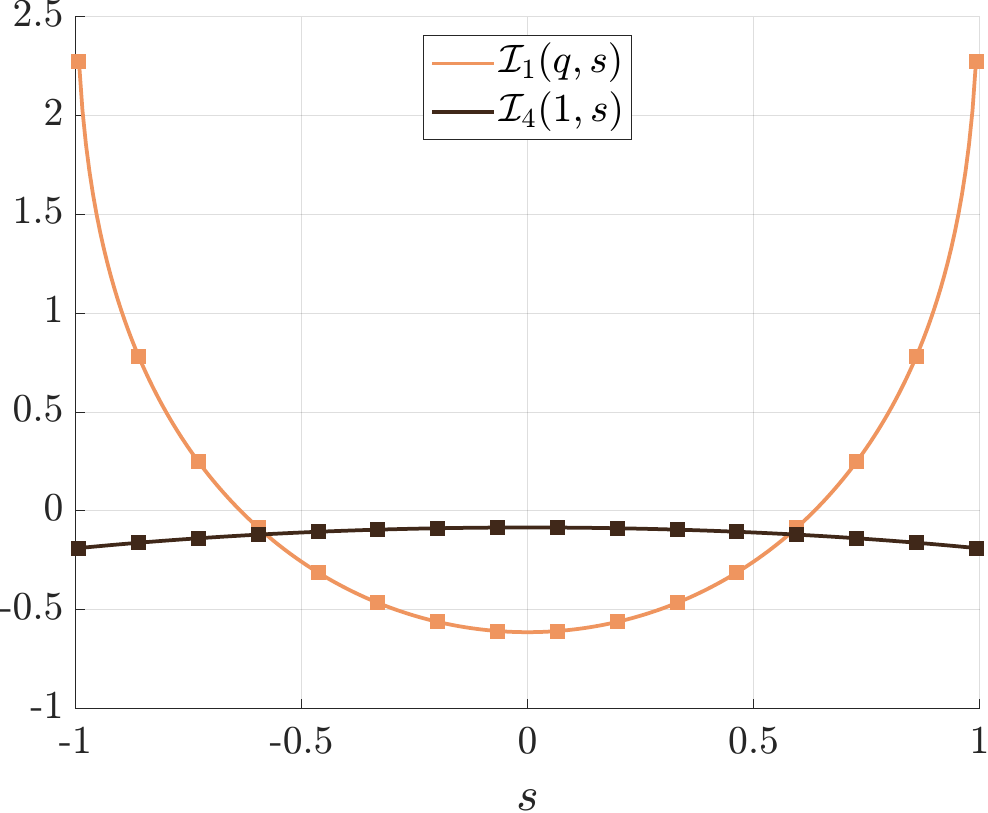}};
\node[anchor=north west, font=\footnotesize] at ([xshift=0.6cm,yshift=-0.14cm]img.north west) {(a)};
\end{tikzpicture}
\end{subfigure}
\begin{subfigure}[t]{0.492\linewidth}
\centering
\begin{tikzpicture}
\node[inner sep=0, anchor=south west] (img) at (0,0)
{\includegraphics[width=\linewidth]{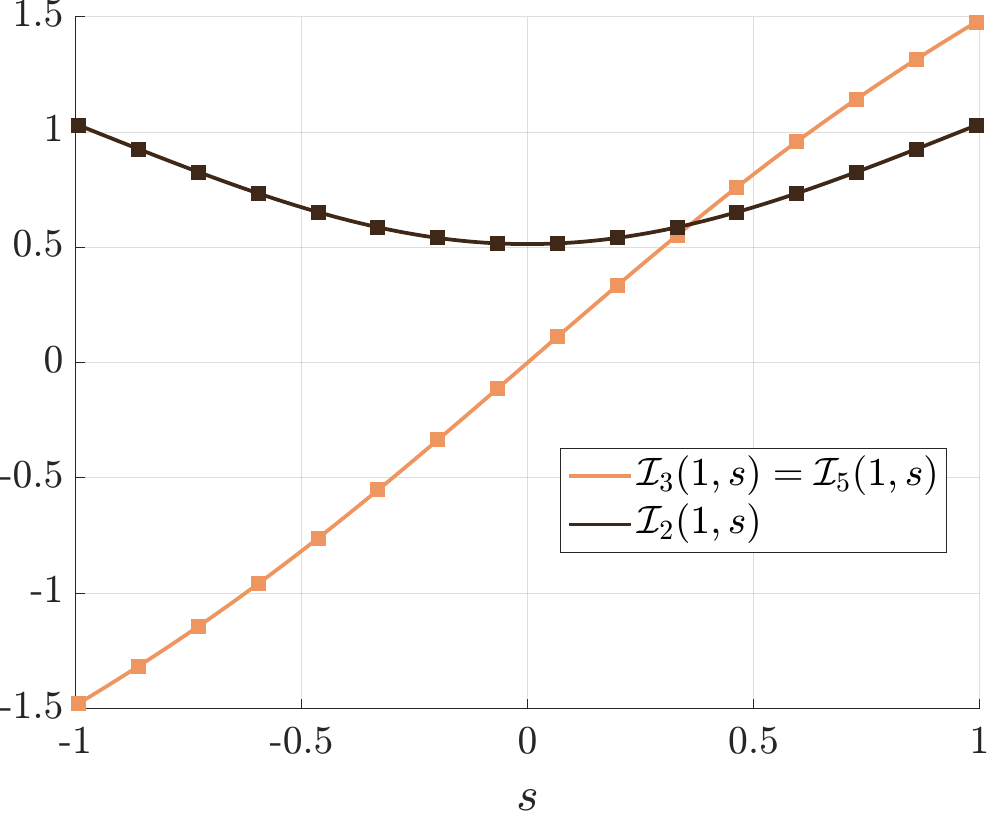}};
\node[anchor=north west, font=\footnotesize] at ([xshift=0.6cm,yshift=-0.14cm]img.north west) {(b)};
\end{tikzpicture}
\end{subfigure}
\caption{Validation of the direct panel-midpoint evaluation with $nS=256$ against analytical and semi-analytical reference solutions. (a) $\curlyI_1(q,s)$ for a straight filament with $q(s)=\sqrt{1-s^2}$ and $\curlyI_4(1,s)$ for a circular-arc filament with $R=2/\pi$. (b) $\curlyI_2(1,s)$ and $\curlyI_3(1,s)=\curlyI_5(1,s)$ for a helical filament with $a=1$ and $R=1/\pi$. The squares show the reference solutions in Eq.~\eqref{appendix_I2_helical}, Eq.~\eqref{appendix_I3_I5_helical}, Eq.~\eqref{appendix_I4_closed_form_circular_arc} and Eq.~\eqref{appendix_I1_closed_form_straight}.}
\label{fig:integral_validation}
\end{figure}

We construct independent analytical and semi-analytical reference solutions for the five integral operators in order to validate their direct numerical evaluation. The direct curves in Fig.~\ref{fig:integral_validation} use the panel-midpoint method with $nS=256$ centreline collocation points. The relative errors and computational costs of the trapezium, panel-midpoint and Gauss--Legendre methods are compared subsequently in Table~\ref{tab:appendix_table}.

The operators $\curlyI_3$ and $\curlyI_5$ vanish for any planar centreline, since $\bvRo$ lies in the plane of the curve whereas $\binorhat$ is perpendicular to it. A non-planar filament is therefore required to construct non-zero benchmarks for these operators. By contrast, $\curlyI_2$ can be non-zero for a general planar centreline; however, the simple planar geometries considered below, namely circular-arc and straight filaments, give $\curlyI_2=0$, and we did not identify another planar geometry leading to a comparably useful closed or semi-analytical expression. We therefore first consider a helical filament, which provides non-zero benchmarks for all three operators and reduces them to one-dimensional integrals suitable for semi-analytical evaluation.

We use the helical centreline defined in Eq.~\eqref{r_helical} for $-1\leq s\leq1$. The helix has radius $R/q_a$ and axial rise $2\pi aR/q_a$ per turn. Thus, $R>0$ controls the radial scale and number of turns at fixed $a$, while $a\geq0$ controls the pitch. Since $|\rc_{\text{hel}}'(s)|=1$, $s$ is an arclength parameter and the total centreline arclength is 2. Setting $a=0$ gives a circular arc, whose straight-filament limit follows as $R\to\infty$. Direct differentiation of Eq.~\eqref{r_helical} and application of the Serret--Frenet relations in Eq.~\eqref{serret_frenet_eqns} give
\begin{gather}
\curvature(s)=\frac{1}{Rq_a}, \quad \norhat(s)=-\Big(\cos(s/R),\sin(s/R),0\Big), \quad
\binorhat(s)=\frac{1}{q_a}\Big(a\sin(s/R),-a\cos(s/R),1\Big), \nonumber \\
\torsion(s)=\frac{a}{Rq_a}, \quad
|\bvRo|=\frac{2R}{q_a}\sqrt{\sin^2\bigg(\frac{\sdum-s}{2R}\bigg)+a^2\bigg(\frac{\sdum-s}{2R}\bigg)^2}, \nonumber \\
\bvRo\cdot\norhat(\sdum)=\frac{2R}{q_a}\sin^2\bigg(\frac{\sdum-s}{2R}\bigg)=-\bvRo\cdot\norhat(s), \nonumber \\
\bvRo\cdot\binorhat(\sdum)=\frac{a}{q_a^2}\bigg[R\sin\bigg(\frac{\sdum-s}{R}\bigg)-(\sdum-s)\bigg]=\bvRo\cdot\binorhat(s).
\label{appendix_serret_frenet_helical}
\end{gather}
For convenience, define
\begin{gather}
x_{\pm}(s)=\frac{1\pm s}{2R}, \quad Q_a(w)=\sqrt{a^2w^2+\sin^2w}.
\label{appendix_helical_auxiliary}
\end{gather}
Choosing the activity and filament profile such that $\crossradius\zerothorder{\modactiv}_{c,1}=1$, substitution into Eq.~\eqref{integral_operators} gives
\begin{gather}
\curlyI_2(1,s)=\frac{a^2}{2R}\Big[\curlyH_2\big(x_+(s)\big)+\curlyH_2\big(x_-(s)\big)\Big], \quad \curlyH_2(x)=\int_0^x\frac{w^2-\sin^2w}{Q_a^3(w)}\dd w.
\label{appendix_I2_helical}
\end{gather}
Although the integrand is regular at $w=0$, its direct numerical evaluation near the origin is susceptible to subtractive cancellation. For a sufficiently small argument $\delta\ll1$, termwise integration of its Taylor expansion gives
\begin{gather}
\curlyH_2(\delta)=\frac{\delta^2}{6q_a^3}+\frac{11-4a^2}{360q_a^5}\delta^4+\frac{8a^4-96a^2+71}{15120q_a^7}\delta^6 \nonumber \\
+\frac{-32a^6+1296a^4-3612a^2+1185}{1814400q_a^9}\delta^8+\curlyO(\delta^{10}).
\label{appendix_H2_small_argument_approximation}
\end{gather}
For arguments larger than $\delta$, the expansion in Eq.~\eqref{appendix_H2_small_argument_approximation} is used over $[0,\delta]$ and standard numerical quadrature is applied over the remaining interval.

Similarly, choosing the activity and filament profile such that $\crossradius\zerothorder{\modactiv}_{s,1}=1$ and $\zerothorder{\modactiv}_0=1$ gives
\begin{gather}
\curlyI_3(1,s)=\frac{aq_a}{4R}\Big[\curlyH_3\big(x_+(s)\big)-\curlyH_3\big(x_-(s)\big)\Big]=\curlyI_5(1,s), \quad
\curlyH_3(x)=\int_0^x\frac{2w-\sin(2w)}{Q_a^3(w)}\dd w.
\label{appendix_I3_I5_helical}
\end{gather}
The corresponding small-argument expansion is
\begin{gather}
\curlyH_3(\delta)=\frac{4}{3q_a^3}\delta+\frac{6-4a^2}{45q_a^5}\delta^3+\frac{16a^4-108a^2+51}{3150q_a^7}\delta^5
+\frac{-80a^6+1848a^4-3414a^2+783}{396900q_a^7}\delta^7 \nonumber \\
+\frac{256a^8-18688a^6+93760a^4-78792a^2+10629}{44906400q_a^{11}}\delta^9+\curlyO(\delta^{11}).
\label{appendix_H3_small_argument_approximation}
\end{gather}

We next set $a=0$ in Eq.~\eqref{r_helical}, which reduces the helical centreline to the planar circular arc
\begin{gather}
\rc_{\mathrm{arc}}(s)=\big(R\cos(s/R)-R,R\sin(s/R),0\big).
\label{appendix_r_circular_arc}
\end{gather}
We take $R>1/\pi$ to avoid overlap of the filament endpoints, noting that $R=1/\pi$ corresponds to a complete circle. The Serret--Frenet quantities in Eq.~\eqref{appendix_serret_frenet_helical} then reduce to
\begin{gather}
\curvature(s)=\frac{1}{R}, \quad \norhat(s)=-\Big(\cos(s/R),\sin(s/R),0\Big), \quad \binorhat(s)=(0,0,1), \quad
\torsion(s)=\bvRo\cdot\binorhat(s)=0, \nonumber \\
|\bvRo|=2R\sin\bigg(\frac{|\sdum-s|}{2R}\bigg), \quad
\bvRo\cdot\norhat(\sdum)=2R\sin^2\bigg(\frac{\sdum-s}{2R}\bigg)=-\bvRo\cdot\norhat(s).
\label{appendix_serret_frenet_circular_arc}
\end{gather}
For this geometry, $\curlyI_2$, $\curlyI_3$ and $\curlyI_5$ vanish, whereas $\curlyI_4$ remains non-zero. Choosing the activity and filament profile such that $\zerothorder{\modactiv}_0=1$, substitution into Eq.~\eqref{integral_operators} gives
\begin{gather}
\curlyI_4(1,s)=-\frac{1}{2R}\int_{-1}^{1}\Bigg[\frac{1}{2R\sin\big(|\sdum-s|/2R\big)}-\frac{1}{|\sdum-s|}\Bigg]\dd\sdum \nonumber \\
=-\frac{1}{2R}\ln\Bigg[\frac{16R^2}{1-s^2}\frac{\cos(s/2R)-\cos(1/2R)}{\cos(s/2R)+\cos(1/2R)}\Bigg].
\label{appendix_I4_closed_form_circular_arc}
\end{gather}
The closed-form expression follows by splitting the integration interval at $\sdum=s$, introducing the substitution $w=(\sdum-s)/2R$, using the derivative
\begin{gather}
\frac{\dd}{\dd w}\ln\left(\tan\left(\frac{w}{2}\right)\right)=\frac{1}{\sin w},
\label{appendix_ln_tan_derivative}
\end{gather}
and simplifying the resulting product of tangent functions. An equivalent expression for this integral was also obtained by~\cite{katsamba22}.

Finally, taking the limit $R\to\infty$ in Eq.~\eqref{appendix_r_circular_arc} reduces the circular arc to the straight centreline
\begin{gather}
\rc_{\mathrm{str}}(s)=(0,s,0).
\label{appendix_r_str}
\end{gather}
Since the curvature vanishes, the Serret--Frenet normal is not uniquely defined. However, the limiting frame inherited from the circular arc may be chosen as $\tanhat=(0,1,0)$, $\norhat=(-1,0,0)$ and $\binorhat=(0,0,1)$. The corresponding geometrical quantities are
\begin{gather}
\curvature(s)=\torsion(s)=0, \quad |\bvRo|=|\sdum-s|, \quad \bvRo\cdot\norhat(s)=\bvRo\cdot\binorhat(s)=0.
\label{appendix_serret_frenet_str}
\end{gather}
Thus, the geometrical operators $\curlyI_2$--$\curlyI_5$ vanish, while $\curlyI_1$ remains non-zero for a non-uniform argument. Choosing activity and filament profile such that $\zerothorder{\modactiv}_0 (s)=q(s)$, for $q(s)=\sqrt{1-s^2}$, then the definition in Eq.~\eqref{integral_operators} gives
\begin{gather}
\curlyI_1 (q,s)=\int_{-1}^{1}\frac{q(\sdum)-q(s)}{|\sdum-s|} \dd\sdum= 2q(s) \Big[ \ln\big(2q(s)\big)-1 \Big]+2s\arcsin(s).
\label{appendix_I1_closed_form_straight}
\end{gather}
The closed-form expression follows by splitting the integration interval at $\sdum=s$ and using
\begin{gather}
\frac{\dd}{\dd\sdum}\Big[q(s)\ln\big(1-s\sdum+q(s)q(\sdum)\big)-q(\sdum)+s\arcsin(\sdum)\Big]=\frac{sq(\sdum)+\sdum q(s)}{1-s\sdum+q(s)q(\sdum)}, \nonumber \\
\big(q(s)-q(\sdum)\big)\big(1-s\sdum+q(s)q(\sdum)\big)=(\sdum-s)\big(sq(\sdum)+\sdum q(s)\big).
\label{appendix_useful_formulas_for_I1_integral_straight}
\end{gather}
An equivalent expression for this integral was also obtained by~\cite{katsamba22}.

To quantify the agreement between the direct numerical evaluations and the analytical or semi-analytical benchmark expressions, we define the maximum relative infinity-norm error across the five operators by
\begin{gather}
\curlyE_{\max}=\max_{j=1,\ldots,5}\frac{\left\|\curlyI_j^{\mathrm{num}}-\curlyI_j^{\mathrm{ref}}\right\|_{\infty}}{\left\|\curlyI_j^{\mathrm{ref}}\right\|_{\infty}}.
\label{appendix_integral_error_definition}
\end{gather}
Here, the numerical and reference solutions are evaluated at the same centreline collocation points.

For these benchmark calculations, the trapezium rule uses data at uniform source nodes, including the filament endpoints. The panel-midpoint and Gauss--Legendre rules require data at panel midpoints and Gauss--Legendre nodes, respectively. The trapezium rule includes an explicit odd-term correction, which vanishes on the uniform grid. The odd terms cancel between the two adjacent panels in the panel-midpoint rule, whereas the Gauss--Legendre method subtracts and restores them analytically on those panels.

\begin{table}[htbp]
\centering
\small
\begin{tabular}{|c|c|c|c|c|c|c|}
\hline
\multicolumn{1}{|c|}{} &
\multicolumn{2}{c|}{Trapezium} &
\multicolumn{2}{c|}{Panel-midpoint} &
\multicolumn{2}{c|}{Gauss--Legendre ($nQ=2$)}\\
\hline
$nS$ & $\curlyE_{\max}$ & $T$ (s) & $\curlyE_{\max}$ & $T$ (s) & $\curlyE_{\max}$ & $T$ (s)\\
\hline
$64$   & $1.86\times10^{-2}$ & $0.0022$ & $3.44\times10^{-3}$ & $0.0047$ & $9.26\times10^{-4}$ & $0.1051$\\
$128$  & $1.11\times10^{-2}$ & $0.0059$ & $2.03\times10^{-3}$ & $0.0062$ & $5.53\times10^{-4}$ & $0.8528$\\
$256$  & $6.96\times10^{-3}$ & $0.0246$ & $1.27\times10^{-3}$ & $0.0277$ & $3.48\times10^{-4}$ & $1.7673$\\
$512$  & $4.52\times10^{-3}$ & $0.0710$ & $8.24\times10^{-4}$ & $0.0669$ & $2.26\times10^{-4}$ & $7.1049$\\
$1024$ & $3.01\times10^{-3}$ & $0.1805$ & $5.47\times10^{-4}$ & $0.2102$ & $1.50\times10^{-4}$ & $29.2443$\\
$2048$ & $2.03\times10^{-3}$ & $0.5484$ & $3.69\times10^{-4}$ & $0.5814$ & $1.01\times10^{-4}$ & $112.4575$\\
$4096$ & $1.39\times10^{-3}$ & $1.8668$ & $2.52\times10^{-4}$ & $1.8601$ & $6.94\times10^{-5}$ & $406.0420$\\
\hline
\end{tabular}
\caption{Numerical convergence and computational efficiency of the direct integral evaluations under refinement of the number $nS$ of centreline collocation points. The relative infinity-norm error $\curlyE_{\max}$ is the maximum over the five benchmark integral operators, and $T$ is their total direct evaluation time in seconds.}
\label{tab:appendix_table}
\end{table}

For the Gauss--Legendre method, $nQ=1$ is equivalent to panel-midpoint quadrature. We therefore tested the distinct Gauss--Legendre rules $nQ=2,4,8,16$ and $32$. The choice $nQ=2$ is the least costly stable Gauss--Legendre rule that satisfies $\curlyE_{\max}<\curlyE_{\mathrm{tol}}$ with $\curlyE_{\mathrm{tol}}=2\times10^{-3}$ already at $nS=32$. The eventual $\curlyE_{\max}=O(nS^{-1/2})$ decrease, limited by the square-root endpoint behaviour in $\curlyI_1$, is accompanied by direct evaluation costs of $O(nS^2)$ for the trapezium and panel-midpoint rules and $O(nS^2nQ)$ for Gauss--Legendre quadrature.

At this common accuracy threshold, the trapezium rule requires $nS=4096$, the panel-midpoint method requires $nS=256$, and the Gauss--Legendre method with $nQ=2$ requires $nS=32$. Their respective direct evaluation times are $1.8668$\,s, $0.0277$\,s and $0.0355$\,s. The panel-midpoint method is therefore the least costly method satisfying the prescribed accuracy and is used with $nS=256$ for the remaining calculations. Its efficiency is consistent with the finite odd near-diagonal structure derived in Appendix~\ref{appendix_analytical_convergence_integral_operators}, whose leading contributions cancel between the two equal panels adjacent to an interior evaluation point on the uniform centreline grid.

\section{Iterative solution for linear reaction kinetics}\label{appendix_LRK_algorithm}
We solve the LRK equations using relaxed fixed-point (Picard) iteration with continuation in the Damköhler number. The concentration dependence is represented by the identity mapping
\begin{gather}
\modactiv(c,s,\theta)=\activity(s,\theta)+\Damkohler\,\curlyW\big(c(s,\theta)\big), \quad \curlyW(f)=f.
\label{appendix_LRK_identity_mapping}
\end{gather}
Since the nonzero angular modes satisfy explicit algebraic relations, iteration is required only for the zeroth Fourier modes $\zerothorder{c}_0$ and $\firstorder{c}_0$.

The prescribed activity, filament profile and centreline geometry remain fixed throughout the calculation. The initial concentration modes are obtained from the PSA solution in Section~\ref{PSA},
\begin{gather}
\zerothorder{c}_{0,(0)}=\zerothorder{c}_{0,\mathrm{PSA}}, \quad \firstorder{c}_{0,(0)}=\firstorder{c}_{0,\mathrm{PSA}}, \quad L(s)=\ln\left(\frac{4(1-s^2)}{\epsslend^2\crossradius^2(s)}\right).
\label{appendix_LRK_initialisation}
\end{gather}
The parenthesised subscript $(k)$ denotes the Picard iteration index, while the superscripts denote algebraic orders in $\epsslend$. The prescribed contribution $\curlyI_1(\activity_0,s)$ is evaluated once using the PSA identity $\curlyI_1(\activity_0,s)=2\zerothorder{c}_{0,\mathrm{PSA}}-\activity_0L$.

We approach the target Damköhler number through equally spaced continuation values $\Damkohler_{(d)}$, including zero and the target value. At the first value, the initial guesses are the PSA modes in Eq.~\eqref{appendix_LRK_initialisation}. At each subsequent value, the final zeroth Fourier modes from the preceding calculation provide the initial guesses. The iteration index is restarted for each solve, and $\Damkohler_{(d)}$ remains fixed during its leading-order and next-order iterations. Dependence on the continuation index is suppressed in the concentration notation below.

The centreline integrals are evaluated using the quadrature described in Appendix~\ref{appendix_numerical_validation_integral_operators}, with the endpoint treatment and evaluation-point restrictions discussed in Appendix~\ref{appendix_analytical_convergence_integral_operators}. At quadrature points, the prescribed profile and activity are evaluated directly, while the iterated zeroth concentration modes are evaluated by cubic-spline interpolation before multiplication by the profile.

We first compute the leading-order zeroth Fourier mode. Retaining the local concentration-dependent term on the left-hand side of Eq.~\eqref{c_lead_LRK_Da_eps0} gives the Picard update before relaxation,
\begin{gather}
\zerothorder{c}_{0,(k+1)}=\frac{\activity_0L+\curlyI_1(\activity_0,s)+\Damkohler_{(d)}\curlyI_1\big(\crossradius\zerothorder{c}_{0,(k)},s\big)}{2-\Damkohler_{(d)}\crossradius L}.
\label{appendix_LRK_leading_concentration_update}
\end{gather}
Spatial arguments are suppressed outside the integral operators. The leading-order loop terminates when the maximum pointwise change between successive iterates, divided by the larger of unity and the magnitude of the previous iterate, falls below a small tolerance. This criterion is evaluated after relaxation, and the loop is limited to a maximum number of iterations.

The leading-order cosine and sine modes are obtained directly from Eq.~\eqref{c_lead_LRK_Da_eps0}. Retaining $N$ nonzero angular harmonics gives
\begin{gather}
\zerothorder{c}_{c,n}=\frac{\activity_{c,n}}{n-\Damkohler_{(d)}\crossradius}, \quad \zerothorder{c}_{s,n}=\frac{\activity_{s,n}}{n-\Damkohler_{(d)}\crossradius}, \quad 1\leq n\leq N.
\label{appendix_LRK_leading_angular_modes}
\end{gather}
Their first harmonics provide the forcing for the next-order zeroth mode. The corresponding leading-order modified-activity mean is $\zerothorder{\modactiv}_0(c,s)=\activity_0(s)+\Damkohler_{(d)}\crossradius(s)\zerothorder{c}_0(s)$.

We next compute the next-order zeroth Fourier mode, holding the leading-order modes and the associated geometric forcing fixed. Rearranging the zeroth-mode relation in Eq.~\eqref{c_next_LRK_Da_eps0} gives the Picard update before relaxation,
\begin{gather}
\firstorder{c}_{0,(k+1)}=\frac{-\frac{1}{2}\crossradius\curvature\zerothorder{c}_{c,1}-\curlyI_2\big(\crossradius\zerothorder{c}_{c,1},s\big)+\curlyI_3\big(\crossradius\zerothorder{c}_{s,1},s\big)+\Damkohler_{(d)}\curlyI_1\big(\crossradius\firstorder{c}_{0,(k)},s\big)}{2-\Damkohler_{(d)}\crossradius L}.
\label{appendix_LRK_next_concentration_update}
\end{gather}
The next-order loop terminates when the scaled change in $\firstorder{c}_0$ falls below the same tolerance, using the pointwise scaling described above. The criterion is again evaluated after relaxation, with a maximum number of iterations.

The next-order cosine and sine modes are then obtained directly from Eq.~\eqref{c_next_LRK_Da_eps0},
\begin{gather}
\firstorder{c}_{c,1}=\frac{\frac{1}{2}\crossradius\curvature(L-3)\zerothorder{\modactiv}_0-\crossradius\curlyI_4\big(\zerothorder{\modactiv}_0,s\big)}{1-\Damkohler_{(d)}\crossradius}, \quad \firstorder{c}_{s,1}=-\frac{\crossradius\curlyI_5\big(\zerothorder{\modactiv}_0,s\big)}{1-\Damkohler_{(d)}\crossradius}, \nonumber \\
\firstorder{c}_{c,n}=\frac{\crossradius\curvature\zerothorder{c}_{c,n-1}}{2(n-\Damkohler_{(d)}\crossradius)}, \quad \firstorder{c}_{s,n}=\frac{\crossradius\curvature\zerothorder{c}_{s,n-1}}{2(n-\Damkohler_{(d)}\crossradius)}, \quad 2\leq n\leq N.
\label{appendix_LRK_next_angular_modes}
\end{gather}
After both zeroth-mode loops terminate, their final iterates provide the initial guesses for the next continuation value. In the implementation, only the first leading-order angular modes needed for the next-order forcing are evaluated at intermediate continuation values. The remaining angular modes are evaluated at the target Damköhler number.

Finally, at the target value $\Damkohler_{(d)}=\Damkohler$, the leading-order and next-order concentration fields are reconstructed using
\begin{gather}
2\pi c^{(j)}(s,\theta)=c^{(j)}_0(s)+\sum_{n=1}^{N}\Big[c^{(j)}_{c,n}(s)\cos(n\thetamode)+c^{(j)}_{s,n}(s)\sin(n\thetamode)\Big],
\label{appendix_LRK_reconstruction}
\end{gather}
for $j=0,1$. The implementation retains $N=n\Theta-1$ harmonics, where $n\Theta$ is the number of azimuthal evaluation points. The surface concentration through the first algebraic correction is then assembled according to Eq.~\eqref{c_A_eps_expansion}.

\bibliographystyle{unsrtnat}
\bibliography{Clean_Bibliography}
\end{document}